\documentclass[11pt]{article}

\usepackage{latexsym,amssymb}
\usepackage{amsthm}
\usepackage{indentfirst}
\usepackage{amsmath}
\usepackage{mathrsfs}
\usepackage{xcolor}
\usepackage{fourier}
\usepackage[colorlinks=true,urlcolor=blue,backref=page]{hyperref}

\usepackage[a4paper,text={160true mm,230true mm},centering,top=35true mm,head=5true mm,headsep=2.5true mm,foot=8.5true mm]{geometry}

\newtheorem{theoremalph}{Theorem}

\newtheorem*{Main Theorem}{Main Theorem}

\newtheorem{Theorem}{Theorem}[section]
\newtheorem*{Theorem A}{Theorem A}
\newtheorem*{Theorem B}{Theorem B}

\newtheorem{Proposition}[Theorem]{Proposition}
\newtheorem{Lemma}[Theorem]{Lemma}

\newtheorem{Corollary}[Theorem]{Corollary}

\newtheorem{Claim-numbered}[Theorem]{Claim}

\theoremstyle{definition}
\newtheorem{Definition}[Theorem]{Definition}

\newtheorem{Remark}[Theorem]{Remark}

\newtheorem{Remark-numbered}[Theorem]{Remark}
\numberwithin{equation}{section}

 \def\NN{{\mathbb N}} 

 \def\RR{{\mathbb R}}

 \def\ZZ{{\mathbb Z}}

\def\cA{{\cal A}}  \def\cG{{\cal G}}  
\def\cB{{\cal B}}  \def\cH{{\cal H}}  \def\cT{{\cal T}}
  \def\cI{{\cal I}}  
   \def\cP{{\cal P}} 
\def\cE{{\cal E}}   \def\cQ{{\cal Q}}

\newcommand{\loc}{\operatorname{loc}}

\def\Id{\operatorname{Id}}

\def\dim{\operatorname{dim}}

\def\diam{\operatorname{diam}}

\def\supp{\operatorname{supp}}

\def\e{{\varepsilon}}

\def\lip{\operatorname{Lip}}

\def\Leb{\operatorname{Leb}}

\newcommand{\dist}{\operatorname{dist}}

\newcommand{\Hol}{\operatorname{Hol}}
\newcommand{\sB}{\mathscr{B}}
\newcommand{\graph}{\operatorname{graph}}

\def\1{\mathbf{1}}

\hypersetup{pdftitle={Characterization of Measures Satisfying Pesin's Entropy Formula in Banach Spaces}}

\begin{document}

\title{Characterization of measures satisfying Pesin's entropy formula in Banach spaces}
\author{Chiyi Luo, Wenhui Ma and Yun Zhao\textsuperscript{*}}
\date{}
\makeatletter
\renewcommand{\@maketitle}{%
  \vspace*{-8mm}%
  \centering
  {\linespread{1.08}\LARGE \@title\par}%
  \vspace{1.1em}%
  {\large \@author\par}%
  \vspace{.65em}%
}
\makeatother
\maketitle

\begingroup
\renewcommand{\thefootnote}{}
\makeatletter
\renewcommand{\@makefntext}[1]{\noindent#1}
\makeatother
\footnotetext[0]{%
  \noindent\makebox[5.5em][l]{\textit{MSC2020.}}Primary:~37D25, 37A35.\quad Secondary:~37C40, 37L40.\par
  \noindent\makebox[5.5em][l]{\textit{Keywords.}}SRB measure, Pesin's entropy formula, zero Lyapunov exponent, Banach space.\par
  \nobreak\vskip .4\baselineskip
  \hrule width .4\columnwidth height .4pt
  \nobreak\vskip .4\baselineskip
  \noindent\hspace*{1.8em}This work was partially supported by National Key R\&D Program of China (2022YFA1005802).
  C.~Luo is partially supported by NSFC (12501244) and Early-Career Young Scientists and Technologists Project of Jiangxi Province (20252BEJ730033).
  Y.~Zhao is partially supported by NSFC (12271386).}
\endgroup

\begin{abstract}
 We study $C^{1+\alpha}$ injective mappings on a separable Banach space admitting a compact invariant set of finite upper box dimension.
 We prove that an invariant Borel probability measure with at least one positive Lyapunov exponent is an SRB measure if and only if it satisfies Pesin's entropy formula.
 Unlike in the work of Blumenthal and Young [Invent. Math. 207 (2017), 833--893], zero Lyapunov exponents are allowed.
 The main step in the proof is to control the entropy transverse to the unstable manifolds by applying Brown's bi-Lipschitz unstable holonomy theorem to finite-dimensional $C^{1+\alpha}$ local center-unstable plaques.
 \end{abstract}

\tableofcontents

%======================================================================
\section{Introduction}\label{SEC:Intro}
%======================================================================
Sinai--Ruelle--Bowen (SRB) measures play an important role in the study of dissipative dynamical systems.
In such systems, volume is generally not preserved, and orbits often approach attractors of zero volume.
SRB measures describe the long-term statistical behavior of typical initial points and are characterized by having absolutely continuous conditional measures along unstable manifolds.
They play a role in dissipative systems similar to that of Liouville measures in Hamiltonian systems.
The theory of SRB measures was developed by Sinai~\cite{Sinai72}, Ruelle~\cite{Ruelle76}, and Bowen~\cite{Bowen08} for uniformly hyperbolic systems (Anosov diffeomorphisms and Axiom~A attractors) and has since played an important role in the study of nonuniformly hyperbolic systems.

A fundamental problem in the theory of SRB measures is their characterization in terms of Pesin's entropy formula, which relates metric entropy, an information-theoretic measure of orbit complexity, to positive Lyapunov exponents, which describe the expansion along unstable directions.
For $C^1$ mappings of compact finite-dimensional Riemannian manifolds, Ruelle~\cite{Ruelle} showed that the metric entropy is bounded above by the sum of the positive Lyapunov exponents, counted with multiplicity.
Pesin~\cite{Pes77} proved that equality holds for $C^2$ volume-preserving diffeomorphisms, giving what is now known as Pesin's entropy formula.
Ledrappier and Strelcyn~\cite{LS1983} subsequently established Pesin's entropy formula for SRB measures, and Ledrappier~\cite{Led84} proved the converse for hyperbolic measures (i.e., measures with no zero Lyapunov exponents).
Ledrappier and Young~\cite{LY85} obtained the full characterization of SRB measures in terms of Pesin's entropy formula for $C^2$ diffeomorphisms of compact manifolds, allowing zero Lyapunov exponents.
More recently, Brown~\cite{Brown} established bi-Lipschitz holonomy estimates inside center-stable manifolds in the $C^{1+\alpha}$ setting, which allowed him to obtain the same characterization for $C^{1+\alpha}$ diffeomorphisms.

Many dynamical systems arising in physics and applied mathematics, such as those generated by nonlinear dissipative partial differential equations (in particular, parabolic equations) and delay differential equations, are naturally defined on infinite-dimensional Banach or Hilbert spaces.
Their time-$1$ maps are often injective and of class $C^{1+\alpha}$ (or $C^2$), with compact or asymptotically compact derivatives.
Their long-term dynamics often take place on compact invariant sets of finite box dimension with only finitely many unstable directions.
This has led to considerable interest in the study of ergodic theory in infinite-dimensional spaces.

The multiplicative ergodic theorem was extended to Hilbert spaces by Ruelle~\cite{Ruelle1982} and to Banach spaces by Ma\~n\'e~\cite{Mane83}, Thieullen~\cite{Thie87}, Lian and Lu~\cite{LL2010}, and Gonz\'alez-Tokman and Quas~\cite{GTQ14} (see also Blumenthal~\cite{Blumenthal16}).
Ruelle's inequality in Banach spaces was established by Thieullen~\cite{Thie87} and Li and Shu~\cite{LS14}.
Various aspects of nonuniform hyperbolic theory, including invariant manifolds, horseshoes, and the absolute continuity of stable foliations, have been developed in this setting; see~\cite{BY2,LL2010,LM2020,LY2011}.
Regarding the ergodic properties of SRB measures in Banach spaces, it was recently shown in~\cite{MLZ2026} that every weakly mixing hyperbolic SRB measure is Bernoulli.

Following these developments, much attention has been given to the existence and characterization of SRB measures in infinite-dimensional dynamical systems.
Lu, Wang, and Young~\cite{LWY13} proved the existence of strange attractors supporting SRB measures for periodically forced parabolic PDEs.
Lian, Liu, and Lu~\cite{LLL16,LLL17} established the existence of SRB measures for certain classes of partially hyperbolic attractors in Hilbert and Banach spaces.
As for the characterization of SRB measures in terms of Pesin's entropy formula, Li and Shu~\cite{LS13} established such a characterization for random dynamical systems in Hilbert spaces.
In the setting of separable Banach spaces, where there is no canonical inner product or notion of volume, Blumenthal and Young~\cite{BY1} developed a theory of induced volumes and determinants on finite-dimensional subspaces and proved that, for $C^2$ mappings, an invariant measure with no zero Lyapunov exponents is an SRB measure if and only if it satisfies Pesin's entropy formula.
For random dynamical systems in Banach spaces, Luo and Zhao~\cite{LZ2024} proved that every random SRB measure satisfies Pesin's entropy formula, allowing zero Lyapunov exponents.
They also proved the converse under the additional assumptions that there are no zero Lyapunov exponents and that the invariant set has finite box dimension (visibility).

A natural question is whether the Ledrappier--Young characterization of SRB measures in terms of Pesin's entropy formula holds for $C^{1+\alpha}$ mappings in Banach spaces without excluding zero Lyapunov exponents.
The main purpose of this paper is to answer this question affirmatively.

Throughout this paper, let $(\cB,|\cdot|)$ be a real separable Banach space.
Suppose that $f:\cB\to\cB$ is a map, $\cA\subset\cB$ is a compact subset, and $\mu$ is a Borel probability measure on $\cB$.
We assume the following standing hypotheses:
\begin{enumerate}
	\item[(H1)] $f$ is $C^{1+\alpha}$ Fr\'echet differentiable and injective with $\alpha \in (0,1]$, and $D_xf$ is injective for every $x\in\cB$.
	\item[(H2)] $f(\cA)=\cA$, $\mu(\cA)=1$, and $\mu$ is $f$-invariant.
	\item[(H3)] For $\mu$-almost every $x\in\cA$, the essential growth rate (see Definition~\ref{Def:alpha-norm}) satisfies
	$$\ell_\alpha(x)=\lim_{n\to\infty}\frac{1}{n}\log|D_xf^n|_\alpha\in[-\infty,0).$$
	\item[(H4)] The upper box dimension $\overline{\dim}_{B}\cA$ is finite.
\end{enumerate}

\begin{Definition}\label{Def:alpha-norm}
	For a bounded linear operator $T:\cB\to\cB$, its measure of noncompactness is defined by
	$$|T|_\alpha=\inf\Big\{r>0:T(B)\ \text{can be covered by finitely many balls of radius}\ r\Big\},$$
	where $B:=\{v\in\cB:|v|\leq 1\}$ is the unit ball in $\cB$.
\end{Definition}

Under \textup{(H1)--(H3)}, the multiplicative ergodic theorem (Theorem~\ref{Thm:MET}) gives, for $\mu$-almost every $x\in\cA$, an at most countable sequence of distinct Lyapunov exponents $\lambda_1(x)>\lambda_2(x)>\cdots$ above $\ell_\alpha(x)$, with multiplicities $m_i(x):=\dim E_i(x)<\infty$.
Since $\ell_\alpha(x)<0$, only finitely many of these exponents can be nonnegative.
In particular, the unstable and center subspaces $E^u(x)$ and $E^c(x)$ are both finite-dimensional.
We denote by $h_\mu(f)$ the metric entropy of $(f,\mu)$ and write
$$
\lambda_{\Sigma}^+(x):=\sum_i m_i(x)\lambda_i^+(x),
$$
where $a^+:=\max\{a,0\}$.
We refer to Section~\ref{SEC:SRB} (Definition~\ref{Def:SRB}) for the precise definition of SRB measures in terms of measurable partitions subordinate to the unstable foliation.
Our main results are as follows.

\begin{theoremalph}\label{thm:A}
	Suppose \textup{(H1)--(H4)} hold, and let $\mu$ be an ergodic $f$-invariant probability measure with $\lambda_1>0$ almost everywhere.
	Then $\mu$ is an SRB measure if and only if Pesin's entropy formula holds:
	$$h_\mu(f)=\sum_i m_i\lambda_i^+.$$
\end{theoremalph}

\begin{theoremalph}\label{thm:B}
	Suppose \textup{(H1)--(H4)} hold, and let $\mu$ be an $f$-invariant probability measure with $\lambda_1(x)>0$ for $\mu$-almost every $x$.
	Then $\mu$ is an SRB measure if and only if Pesin's entropy formula holds:
	$$h_\mu(f)=\int \sum_i m_i(x)\lambda_i^+(x)\,{\rm d}\mu(x).$$
\end{theoremalph}

We first explain the main contribution of this paper and the key difficulty arising from the presence of zero Lyapunov exponents.
In the absence of zero Lyapunov exponents, if the backward orbit of a point $y$ stays in a sufficiently small neighborhood of the backward orbit of $x$ in the corresponding Lyapunov charts, then $y$ belongs to the local unstable manifold of $x$.
This fact allows us to show, by constructing a measurable partition adapted to the Lyapunov charts (see Section~\ref{SEC:Aux-Part}), that $h_\mu(f,\eta)=h_\mu(f)$ for any $f$-decreasing measurable partition $\eta$ subordinate to $W^u$, as in \cite{BY1,LZ2024}.

However, in the presence of zero Lyapunov exponents, the center direction is nontrivial, and the above characterization of local unstable manifolds no longer holds.
We therefore need to estimate the entropy in the directions transverse to the unstable manifolds, as in~\cite{LY85}.
In the infinite-dimensional setting, however, this leads to another fundamental difficulty: the center-stable subspace $E^{cs}$ is infinite-dimensional.
As a result, several arguments in~\cite{LY85} no longer apply, in particular those based on the Besicovitch covering lemma in~\cite[Section~4.1]{LY85}, which is only available in finite-dimensional spaces.

To overcome these difficulties, we first reduce the study of the transverse dynamics to a finite-dimensional setting.
Using measurable Lyapunov inner products on $E^{cu}(x)=E^u(x)\oplus E^c(x)$ and a graph transform with a smooth cutoff in the $\RR^{cu}$-direction only, we construct $C^{1+\alpha}$ local center-unstable plaques $P_x^{cu}$.
These plaques are locally invariant and contain all points whose backward orbits remain sufficiently close to the backward orbit of $x$ in the corresponding Lyapunov charts (see Lemma~\ref{Lem:Geo-Graph} and Remark~\ref{Rem:CU-Back}).

Within these finite-dimensional plaques, we apply Brown's $C^{1+\beta}$ bi-Lipschitz unstable holonomy theorem~\cite{Brown} to compare the distance in a fixed Euclidean center coordinate $\tau:B\to\RR^{d_c}$ with an intrinsic transverse distance $d'_x$ between the unstable leaves in $P_x^{cu}$.
By considering the first return map to $B$ and pulling back dyadic partitions of $\RR^{d_c}$ under $\tau$, we use Kac's lemma to estimate the transverse entropy without using the Besicovitch covering lemma.
This gives $h_\mu(f,\eta)=h_\mu(f)$ and hence proves Theorem~\ref{thm:A}.

The paper is organized as follows.
In Section~\ref{SEC:Prelim}, we recall some classical results in ergodic theory on separable Banach spaces and construct Lyapunov charts with Euclidean center-unstable coordinates.
In Section~\ref{SEC:Partitions}, we recall the construction of measurable partitions subordinate to $W^u$ and measurable partitions adapted to the Lyapunov charts.
In Section~\ref{SEC:CU}, we construct $C^{1+\alpha}$ local center-unstable plaques and use Brown's holonomy theorem to compare the transverse distance $d'_x$ with the distance in the fixed center coordinate $\tau$.
In Section~\ref{SEC:Entropy}, we estimate the transverse entropy and establish the equality $h_\mu(f,\eta)=h_\mu(f)$.
Finally, in Section~\ref{SEC:Proof}, we complete the proofs of Theorems~\ref{thm:A} and~\ref{thm:B}.

\section{Preliminaries}\label{SEC:Prelim}

In this section, we recall some basic facts about the geometry of Banach spaces and several results from smooth ergodic theory in separable Banach spaces~\cite{BY1,LL2010,LM2020,LY2011,LZ2024}, mainly following the framework of \cite{BY1,LZ2024}.

\subsection{Induced volumes}\label{SEC:Induced-volumes}

We first recall the definitions of volume on finite-dimensional subspaces and submanifolds of a Banach space, following Blumenthal and Young~\cite[Section~3]{BY1}.

Let $(\cB, |\cdot|)$ be a separable Banach space.
For a finite-dimensional subspace $E \subset \cB$ with $\dim E = k$, the \emph{induced volume} $m_E$ is the unique Haar measure on $E$ satisfying $m_E(B_E) = \omega_k$, where $B_{E}:= \{v \in E : |v| \le 1\}$ and $\omega_k$ is the Euclidean volume of the unit ball in $\RR^k$.
Given Banach spaces $(\cB_1, |\cdot|_1)$ and $(\cB_2, |\cdot|_2)$, a bounded linear operator $A: \cB_1 \to \cB_2$, and a $k$-dimensional subspace $E \subset \cB_1$, the \emph{determinant} of $A|_E$ is defined by
$$
\det(A|_E) :=
\begin{cases}
	\dfrac{m_{A(E)}(A(B_E))}{m_E(B_E)}, & \dim A(E) = \dim E, \\[8pt]
	0, & \text{otherwise}.
\end{cases}
$$
It follows directly from the definition that, for any $k$-dimensional subspaces $E,F,G\subset\cB$ and linear maps $A:E\to F$ and $B:F\to G$, we have
$\det(BA|_E)=\det(B|_F)\det(A|_E)$.

Let $W \subset \cB$ be a $C^1$ embedded $k$-dimensional submanifold parametrized by a $C^1$ embedding $\phi: U \to \cB$, where $U \subset \RR^k$ is open.
The \emph{induced volume} $\nu_W$ on $W$ is defined by
$$\nu_W(V) := \int_{\phi^{-1}(V)} \det(D_y\phi) \, {\rm d}\Leb_{\RR^k}(y)$$
for every Borel set $V \subset W$, where $\det(D_y\phi)$ is defined with respect to the Euclidean norm on $\RR^k$ and the Banach norm $|\cdot|$ on $T_{\phi(y)}W$.
By the change of variables formula, this definition is independent of the choice of parametrization and extends naturally to injectively immersed finite-dimensional submanifolds.

\subsection{Multiplicative ergodic theorem}\label{SEC:MET}

\begin{Theorem}\label{Thm:MET}
	Let $(f,\mu)$ satisfy {\rm (H1)--(H3)}.
	For any measurable $f$-invariant function $\lambda_\alpha$ on $\cA$ satisfying $\ell_\alpha(x)<\lambda_\alpha(x)<0$, there exist a measurable $f$-invariant set $\Lambda\subset\cA$ with $\mu(\Lambda)=1$, an $f$-invariant measurable function $r:\Lambda\to\NN$, and a measurable family of $f$-invariant functions
	$$
	\lambda_1(x)>\lambda_2(x)>\cdots>\lambda_{r(x)}(x)>\lambda_\alpha(x),~~~~\forall x\in \Lambda,
	$$
	such that there is a measurable splitting
	$$
	\cB=E_1(x)\oplus E_2(x)\oplus\cdots\oplus E_{r(x)}(x)\oplus F(x)
	$$
	for every $x\in\Lambda$, with the following properties:
	\begin{enumerate}
		\item[(1)] For every $x\in\Lambda$ and every $1\leq i\leq r(x)$, $E_i(x)$ is a subspace of finite dimension, $D_xf(E_i(x))=E_i(fx)$ and
		$$
		\lim_{n\to\infty}\frac{1}{n}\log|D_xf^nv|
		=-\lim_{n\to\infty}\frac{1}{n}
		\log\bigl|(D_{f^{-n}x}f^n|_{E_i(f^{-n}x)})^{-1}v\bigr|=\lambda_i(x),
		~~~~\forall v\in E_i(x)\setminus\{0\}.
		$$
		
		\item[(2)] For every $x\in\Lambda$, the subspace $F(x)$ is closed and of finite codimension, $D_xf(F(x))\subset F(fx)$, and
		$$
		\limsup_{n\to\infty}\frac{1}{n}
		\log|D_xf^n|_{F(x)}|\leq\lambda_\alpha(x).
		$$
		
		\item[(3)] For every $x\in\Lambda$ and every $1\leq i\leq r(x)$, let $\pi_i(x)$ denote the projection onto $E_i(x)$ associated with the above splitting. Then
		$$
		\lim_{n\to\pm\infty}\frac{1}{n}\log|\pi_i(f^nx)|=0.
		$$
	\end{enumerate}
\end{Theorem}
For each $x\in\Lambda$ in the above theorem, we call $\lambda_i(x)$ the \textit{Lyapunov exponents} at $x$ and the corresponding splitting the \textit{Oseledets splitting} at $x$.
Note that if $\mu$ is ergodic, then $r(x)$, $\lambda_i(x)$, and $\dim E_i(x)$ are constant $\mu$-almost everywhere.
For each $x\in\Lambda$, we define the unstable, center, and stable subspaces, respectively, by
$$
E^u(x):=\bigoplus_{\lambda_i(x)>0}E_i(x),\qquad
E^c(x):=\bigoplus_{\lambda_i(x)=0}E_i(x),\qquad
E^s(x):=\Big(\bigoplus_{\lambda_i(x)<0}E_i(x)\Big)\oplus F(x).
$$
We also set $E^{cu}(x):=E^u(x)\oplus E^c(x)$ and $E^{cs}(x):=E^c(x)\oplus E^s(x)$, and write $\pi_x^u,\pi_x^c,\pi_x^s,\pi_x^{cu},\pi_x^{cs}$ for the corresponding projections associated with $\cB=E^u(x)\oplus E^c(x)\oplus E^s(x)$.
We next recall the classical Ruelle inequality~\cite{Ruelle} and its extension to maps on separable Banach spaces~\cite{LS14,Thie87}.

\begin{Lemma}\label{Lem:Ruelle}
	Let $f:\cB\to\cB$ be a $C^1$ Fr\'echet differentiable map on a separable Banach space $\cB$, and suppose that $(f,\mu)$ satisfies {\rm (H2)} and {\rm (H3)}. Then
	$$h_\mu(f)\leq \int_{\cA}\sum_i m_i(x)\lambda_i^+(x)\,{\rm d}\mu(x).$$
\end{Lemma}

In the finite-dimensional setting, the following result follows directly from the Ruelle inequality.
In infinite dimensions we need to explain how the box dimension enters the upper bound.

\begin{Lemma}\label{Coro:finite-entropy}
		Let $f:\cB\to\cB$ be a $C^1$ Fr\'echet differentiable map on a separable Banach space $\cB$, and suppose that $(f,\mu)$ satisfies {\rm (H2)} and {\rm (H4)}. Then
	$$
	h_\mu(f)\leq h_{\mathrm{top}}(f|_{\cA})\leq\overline{\dim}_{B}\cA\cdot \lim_{n\to \infty}  \frac{1}{n}\log^{+} \max_{x\in \cA} |D_xf^n| <\infty.
	$$
\end{Lemma}
\begin{proof}
	Set $M_k:=\max_{x\in\cA}|D_xf^k|$.
	By compactness of $\cA$ and continuity of $Df$, we have $M_k<\infty$ for every $k\geq1$.
	Since $\{\log^{+} M_k\}_{k\geq1}$ is subadditive, the limit on the right-hand side exists.
	For simplicity, we write $f:=f|_{\cA}$.
    Since $h_{\mathrm{top}}(f^k)=k\,h_{\mathrm{top}}(f)$, it suffices to prove that, for every $k\geq1$ and every $\delta>0$,
    $$
    h_{\mathrm{top}}(f^k)\leq\overline{\dim}_{B}\cA\cdot\log^+(M_k+\delta).
    $$	
	Fix $k\geq 1$ and $\delta>0$. There exists $r_k>0$ such that $|D_zf^k|\leq M_k+\delta$ whenever $\dist(z,\cA)\leq r_k$.
	In particular, if $x,y\in\cA$ satisfy $|x-y|\leq r_k$, then
	$$|f^k(x)-f^k(y)|\leq (M_k+\delta)|x-y|.$$
	Set $\Lambda_k:=\max\{1,\,M_k+\delta\}$ and fix $0<\e<r_k$.
	Let $E\subset\cA$ be an $(m,\e)$-separated set for $f^k$, that is, for every pair of distinct points $x,y\in E$, there exists $0\leq j<m$ such that $|f^{jk}(x)-f^{jk}(y)|>\e$.
	Therefore, we have $|x-y|>\e\Lambda_k^{-m}$ for all distinct $x,y\in E$.
	
	Let $N(\cA,\rho)$ denote the minimum number of closed balls of radius $\rho$ needed to cover $\cA$.
	By the preceding discussion, every $(m,\e)$-separated set $E$ for $f^k$ satisfies $\#E\leq N(\cA,\e\Lambda_k^{-m}/3)$.
	If $\Lambda_k>1$, then
	\begin{align*}
		\limsup_{m\to\infty}\frac{1}{m}\log \, \sup_E\#E
		\leq\limsup_{m\to\infty}
		\frac{\log N(\cA,\e\Lambda_k^{-m}/3)}{-\log(\e\Lambda_k^{-m}/3)}
		\cdot\frac{-\log(\e\Lambda_k^{-m}/3)}{m}\leq\overline{\dim}_{B}\cA\cdot\log\Lambda_k,
	\end{align*}
	where the supremum is taken over all $(m,\e)$-separated sets for $f^k$.
	If $\Lambda_k\leq1$, then $\#E\leq N(\cA,\e/3)$, and the corresponding upper limit is zero.
	Thus, letting $\e\to 0$, we obtain
	$$
	h_{\mathrm{top}}(f^k)\leq\overline{\dim}_{B}\cA\cdot\log^+(M_k+\delta).
	$$
	Letting $\delta\to 0$, dividing by $k$, and then letting $k\to\infty$ completes the proof.
\end{proof}

\subsection{Lyapunov norms and Lyapunov charts}\label{SEC:Charts}
In this section, we construct Lyapunov norms and Lyapunov charts.
In order to apply Brown's arguments \cite{Brown}, our construction differs slightly from that of Blumenthal and Young \cite{BY1}, though it follows the same basic ideas.

Throughout this subsection, we assume that $\mu$ is ergodic and that $(f,\mu)$ satisfies {\rm (H1)--(H3)}.
Thus, the quantities $\lambda_\alpha(x)$, $r(x)$, $\lambda_i(x)$, and $\dim E_i(x)$ in Theorem~\ref{Thm:MET} are constant on the regular set $\Lambda$ of $\mu$.
We therefore write them simply as $\lambda_\alpha$, $r$, $\lambda_i$, and $\dim E_i$, respectively.
Let $d_u:=\dim E^u(x)$ and $d_c:=\dim E^c(x)$.
Set $d_{cu}:=d_u+d_c$ and $\cI^{cu}:=\{1\leq i\leq r:\lambda_i\geq0\}$.
Define
\begin{equation}\label{eq:lambda0}
	\lambda_0:=\min\big\{|\lambda_\alpha|,\,|\lambda_i|:\lambda_i\neq0\big\}>0.
\end{equation}
Fix a sufficiently small number $0<\e \ll \lambda_0$.

Although there is no natural notion of an orthonormal basis in a Banach space, we can choose a measurable family of ``almost orthonormal'' bases for any measurable finite-dimensional subbundle.
For each $i\in\cI^{cu}$, set $m_i:=\dim E_i$.
By \cite[Lemmas~3--5]{LM2020} (see also \cite[Section~7]{LL2010}), there exist:
\begin{enumerate}
	\item[(1)] a measurable family of bases $\{e_1^i(x),\dots,e_{m_i}^i(x)\}$ of $E_i(x)$ consisting of unit vectors;
	\item[(2)] a strongly measurable family of bounded linear functionals $\{\varphi_1^i(x),\dots,\varphi_{m_i}^i(x)\}$ satisfying
	$$
	\varphi_j^i(x)(v)=a_j,\qquad
	\forall v=\sum_{j=1}^{m_i}a_j e_j^i(x)\in E_i(x),
	\quad \text{and}\quad
	\max_{1\leq j\leq m_i}|\varphi_j^i(x)|\leq C_{m_i},
	$$
	where $C_{m_i}>0$ is a constant depending only on $m_i$.
\end{enumerate}
Here, measurability in {\rm (1)} means that the map $x\mapsto e_j^i(x)$ is measurable for each $j$, while strong measurability in {\rm (2)} means that the map $x\mapsto\varphi_j^i(x)(v)$ is measurable for every $j$ and every $v\in\cB$.
We now define the reference inner product and norm on $E_i(x)$ by
$$\langle u,v\rangle_x^i:=\sum_{j=1}^{m_i}\varphi_j^i(x)(u)\cdot \varphi_j^i(x)(v),\qquad |v|_x^i:=\sqrt{\langle v,v\rangle_x^i}.$$
Then, the norms $|\cdot|_x^i$ and $|\cdot|$ are uniformly equivalent on $E_i(x)$. 
More precisely, for every $x\in \Lambda$ and every $i\in \cI^{cu}$, 
$$
(\sqrt{m_i})^{-1}|v|\leq|v|_x^i\leq\sqrt{m_i}\,C_{m_i}|v|,
\quad\forall v\in E_i(x).
$$
By the separability of $\cB$ (see \cite[Lemma~III.14]{CV77}), the map $(x,w)\mapsto\varphi_j^i(x)(w)$ is jointly measurable.

Note that, throughout the paper, these auxiliary inner products are used only to construct Lyapunov charts.
The induced volumes $m_E$, $\nu_W$, and the determinants $\det(A|_E)$ are always defined with respect to the original Banach norm $|\cdot|$.
We now define the two-sided Lyapunov inner product on $E_i(x)$ by
$$(u,v)_x^i:=\sum_{n\in\ZZ}e^{-2n\lambda_i-2\e|n|}\langle D_xf^n(u),D_xf^n(v)\rangle_{f^n(x)}^i,\quad \|u\|_x^i:=\sqrt{(u,u)_x^i}.$$
For $u=\sum_{i\in\cI^{cu}}u_i$ and $v=\sum_{i\in\cI^{cu}}v_i$ in $E^{cu}(x)=\bigoplus_{i\in\cI^{cu}}E_i(x)$, with $u_i,v_i\in E_i(x)$, we define an inner product and its induced norm on $E^{cu}(x)$ by
$$
(u,v)_x^{cu}:=\sum_{i\in\cI^{cu}}(u_i,v_i)_x^i,
\quad
\|u\|_x^{cu}:=\sqrt{(u,u)_x^{cu}}.
$$
Following \cite[Section~5.1]{BY1} and \cite[Section~3.2]{LZ2024}, we define an adapted norm on the stable subspace $E^s(x)$ by
$$
\|v\|_x^s:=\sum_{n\geq0}e^{n(\lambda_0-\e)}|D_xf^n(v)|.
$$
For $v=v_u+v_c+v_s\in E^u(x)\oplus E^c(x)\oplus E^s(x)$, we define the Lyapunov norm by
$$
\|v\|'_x:=\max\big\{\|v_u\|_x^{cu},\,\|v_c\|_x^{cu},\,\|v_s\|_x^s\big\}.
$$

Combining the standard arguments in \cite[Lemmas~5.1--5.3]{BY1}, \cite[Lemma~2]{LM2020}, and \cite[Lemma~3.4]{LZ2024} with the uniform equivalence of $|\cdot|_x^i$ and $|\cdot|$ and the measurability of $|\cdot|_x^i$, we obtain the following properties after passing, if necessary, to an $f$-invariant measurable subset of $\Lambda$ of full $\mu$-measure (still denoted by $\Lambda$).
\begin{Lemma}\label{Lem:Lyap-Norm}
	The families of inner products $(\cdot,\cdot)_x^{cu}$ and norms $\|\cdot\|'_x$ are Borel measurable in $x$ and satisfy the following properties:
	\begin{enumerate}
		\item[(1)] for every $x\in\Lambda$, every $i\in\cI^{cu}$ and every $u\in E_i(x)$, we have $e^{\lambda_i-\e}\|u\|_x^i\leq\|D_xf(u)\|_{f(x)}^i\leq e^{\lambda_i+\e}\|u\|_x^i$;
		\item[(2)] for every $x\in\Lambda$ and every $v\in E^s(x)$, we have $\|D_xf(v)\|_{f(x)}^s\leq e^{-(\lambda_0-\e)}\|v\|_x^s$;
		\item[(3)] there exists a Borel measurable function $D(x)\geq1$ such that $D(x)^{-1}|u|\leq\|u\|'_x\leq D(x)|u|$ for every $x\in\Lambda$ and every $u\in\cB$, and
		$$
		\lim_{n\to\pm\infty}\frac{1}{n}\log D(f^nx)=0.
		$$
	\end{enumerate}
\end{Lemma}

Let $\RR^{cu}:=\RR^{d_u}\oplus\RR^{d_c}=\RR^u\oplus\RR^c$, equipped with the standard Euclidean norm $\|\cdot\|$.
Since both $(\RR^{cu},\|\cdot\|)$ and $(E^{cu}(x),\|\cdot\|_x^{cu})$ are inner product spaces of the same dimension, and their respective decompositions are orthogonal, we can choose a linear isometry
$$
L_x^{cu}:(\RR^{cu},\|\cdot\|)\longrightarrow(E^{cu}(x),\|\cdot\|_x^{cu})
$$
mapping $\RR^u$ onto $E^u(x)$ and $\RR^c$ onto $E^c(x)$.
Set $\cB'_x:=\RR^u\oplus\RR^c\oplus E^s(x)$ and equip it with the maximum norm
$$
|v|'_x:=\max\big\{\|v_u\|,\,\|v_c\|,\,\|v_s\|_x^s\big\},
\qquad v=v_u+v_c+v_s\in\RR^u\oplus\RR^c\oplus E^s(x).
$$
We then define the linear isomorphism $L_x:(\cB'_x,|\cdot|'_x)\to(\cB,\|\cdot\|'_x)$ by $L_x|_{\RR^{cu}}=L_x^{cu}$ and $L_x|_{E^s(x)}=\Id|_{E^s(x)}$.
By construction, $|L_x^{-1}u|'_x=\|u\|'_x$ for every $u\in\cB$.
It follows from Lemma~\ref{Lem:Lyap-Norm}{\rm (3)} that $\|L_x\|,\|L_x^{-1}\|\leq D(x)$, where the operator norms are taken with respect to $(\cB'_x,|\cdot|'_x)$ and $(\cB,|\cdot|)$.

For each $x\in\Lambda$, define the Lyapunov chart $\Psi_x:\cB'_x\to\cB$ and the connecting map $\tilde{f}_x:\cB'_x\to\cB'_{f(x)}$ by
$$
\Psi_x(v):=x+L_x(v),\qquad
\tilde{f}_x:=\Psi_{f(x)}^{-1}\circ f\circ\Psi_x.
$$
For each $r>0$, denote by $\widetilde{B}_x(r):=\big\{v\in\cB'_x:|v|'_x\leq r\big\}$ the closed ball of radius $r$ in $(\cB'_x,|\cdot|'_x)$.
%Note that $D_0\tilde{f}_x=L_{f(x)}^{-1}\circ D_xf\circ L_x$.

Although our construction of Lyapunov charts differs slightly from those in \cite{BY1,LZ2024}, the same arguments apply.
Indeed, $L_x:(\cB'_x,|\cdot|'_x)\to(\cB,\|\cdot\|'_x)$ is an isometry with $\|L_x\|,\|L_x^{-1}\|\leq D(x)$, and $D$ is tempered by Lemma~\ref{Lem:Lyap-Norm}{\rm (3)}.
For a map $h$ between subsets of normed spaces and $\alpha\in (0,1]$, we denote its $\alpha$-H\"older seminorm by 
$$\Hol_\alpha(h):=\sup_{u\neq v}\frac{\|h(u)-h(v)\|}{\|u-v\|^\alpha},$$ 
where the supremum is taken over all distinct points in the domain of $h$.
Together with the $C^{1+\alpha}$ regularity of $f$ and the compactness of $\cA$, the arguments in \cite[Lemmas~5.2, 5.3]{BY1} and \cite[Lemmas~3.2, 3.4]{LZ2024} yield the following estimates for the connecting maps, after replacing $\Lambda$ by an $f$-invariant subset of full $\mu$-measure if necessary.

\begin{Lemma}\label{Lem:Lyap-Charts}
There exist a Borel measurable function $\ell:\Lambda\to[1,\infty)$ and a constant $\delta_1>0$ such that the following properties hold for every $x\in\Lambda$:
\begin{enumerate}
	\item[(1)] $\ell(x)\geq D(x)$ and $\ell(f^{\pm1}(x))\leq e^\e \ell(x)$;
	\item[(2)] for every $0<\delta\leq\delta_1$, the restriction of $\tilde{f}_x$ to $\widetilde{B}_x(\delta\ell(x)^{-1})$ satisfies
	$$
	\lip\bigl(\tilde{f}_x-D_0\tilde{f}_x\bigr)\leq\delta^{\alpha}
	\quad\text{and}\quad
	\Hol_{\alpha}\bigl(D\tilde{f}_x\bigr)\leq\ell(x)^{\alpha}.
	$$
\end{enumerate}
\end{Lemma}

By \cite[Theorem~4.3(c)]{BY1} (see also \cite[Proposition~3.2]{LZ2024}) and Lusin's theorem, we can choose a family of compact subsets $\{\Lambda_\ell\}_{\ell\geq1}$ of $\Lambda$ with the following properties:
\begin{enumerate}
	\item[(1)] $\Lambda_{\ell_1}\subset\Lambda_{\ell_2}$ whenever $1\leq\ell_1<\ell_2$;
	\item[(2)] $\Lambda_\ell\subset \big\{x\in \Lambda: \ell(x)\leq \ell\big\} $ and $\mu\big(\bigcup_{\ell\geq1}\Lambda_\ell\big)=1$;
	\item[(3)] the Oseledets splitting and the maps $x\mapsto L_x^{cu}$ and $x\mapsto\ell(x)$ are continuous on each $\Lambda_\ell$.
\end{enumerate}
We call these sets $\Lambda_\ell$ \emph{Pesin sets} (or \emph{Pesin uniformity sets}).

%----------------------------------------------------------------------
\subsection{Unstable manifolds}\label{SEC:Unstable}
%----------------------------------------------------------------------
In this subsection, we continue to assume that $\mu$ is ergodic and that $(f,\mu)$ satisfies {\rm (H1)--(H3)}.
We further assume that $\mu$-almost every point has at least one positive Lyapunov exponent, i.e., $\lambda_1>0$, and hence $d_u\geq 1$.
Write $\cB'_x=\RR^u\oplus\cB_x^{cs}$, where $\cB_x^{cs}:=\RR^c\oplus E^s(x)$.
For each $r>0$, set
$$
\widetilde{B}_x^u(r):=\{v\in\RR^u:\|v\|\leq r\},
\qquad
\widetilde{B}_x^{cs}(r):=\{w\in\cB_x^{cs}:|w|'_x\leq r\},
$$
so that $\widetilde{B}_x(r)=\widetilde{B}_x^u(r)+\widetilde{B}_x^{cs}(r)$.
For each integer $n\geq1$, write $\tilde{f}_x^n:=\tilde{f}_{f^{n-1}(x)}\circ\cdots\circ\tilde{f}_x$.

Note that the construction of local unstable manifolds in \cite[Section~6]{BY1} and \cite[Section~4]{LZ2024} allows for zero Lyapunov exponents, and the same graph transform argument applies to $C^{1+\alpha}$ maps (see also \cite{LL2010}).
Reformulating these results in our Lyapunov charts yields the following theorem.

\begin{Theorem}\label{Thm:Unstable}
	There exist constants $\delta_u\in(0,\delta_1]$ and $C_0>1$ such that, for every $0<\delta\leq\delta_u$, there is a unique family of $C^{1+\alpha}$ Fr\'echet differentiable maps
	$$
	g_x:\widetilde{B}_x^u(\delta\ell(x)^{-1})\longrightarrow\widetilde{B}_x^{cs}(\delta\ell(x)^{-1}),
	\quad x\in\Lambda,
	$$
	satisfying the following properties for every $x\in\Lambda$, with respect to the norms $|\cdot|'_x$:
	\begin{enumerate}
		\item[(1)] $g_x(0)=0$, $D_0g_x=0$, $\lip(g_x)\leq1/10$, and $\Hol_\alpha(Dg_x)\leq C_0\ell(x)^\alpha$;
		\item[(2)] $\tilde{f}_x(\graph(g_x))\supset\graph(g_{f(x)})$;
		\item[(3)] for any $u_1,u_2\in\graph(g_x)$ with $\tilde{f}_x(u_1),\tilde{f}_x(u_2)\in\graph(g_{f(x)})$, we have
		$$
		|\tilde{f}_x(u_1)-\tilde{f}_x(u_2)|'_{f(x)}
		\geq(e^{\lambda_0-\e}-\delta^\alpha)|u_1-u_2|'_x.
		$$
	\end{enumerate}
\end{Theorem}

%Shrinking $\delta_u$ if necessary, we may assume that $\delta_u^\alpha<e^{\lambda_0/4}-e^\e$.
For each $x\in\Lambda$ and $0<\delta\leq\delta_u$, define the \emph{local unstable manifold} at $x$ by $W_\delta^u(x)=\Psi_x\bigl(\graph(g_x)\bigr)$.
For simplicity, write $W_{\loc}^u(x):=W_{\delta_u}^u(x)$.
By Theorem~\ref{Thm:Unstable}{\rm (2)} and the injectivity of $f$, for every $x\in\Lambda$, every $y\in W_{\loc}^u(x)$, and every integer $n\geq1$, there exists a unique point $f^{-n}(y)\in W_{\loc}^u(f^{-n}(x))$ satisfying $f^n(f^{-n}(y))=y$.
Assume further that $\delta_u$ satisfies $\delta_u^\alpha<e^{\lambda_0/4}-e^\e$.
The following backward characterization follows from the same argument as in \cite[Lemma~4.2(a)]{LZ2024}.
\begin{Lemma}\label{Lem:Unstable-Char}
	For every $x\in\Lambda$ and every $0<\delta\leq\delta_u$, the local unstable manifold $W_\delta^u(x)$ admits the following equivalent characterization:
	\begin{align*}
		W_\delta^u(x)=\Bigl\{y\in\cB:\|y-x\|'_{x}\leq \delta\ell(x)^{-1},~ ~\|f^{-n}(y)-f^{-n}(x)\|'&_{f^{-n}(x)}\leq\delta_u\ell(f^{-n}x)^{-1},\ \forall n\geq 0,\\
		&\limsup_{n\to\infty}\frac{1}{n}\log |f^{-n}(y)-f^{-n}(x)|	\leq-\frac{\lambda_0}{4}\Bigr\},
	\end{align*}
	where $f^{-n}(y)$ is required to be well defined for every $n\geq1$.
\end{Lemma}

For each $x\in\Lambda$, we define the \emph{global unstable manifold} at $x$ by $W^u(x):=\bigcup_{n\geq0}f^n\bigl(W_{\loc}^u(f^{-n}x)\bigr)$, which is an injectively immersed $d_u$-dimensional $C^{1+\alpha}$ submanifold satisfying $T_yW^u(x)=E^u(y)$ for every $y\in W^u(x)\cap\Lambda$. 

\begin{Remark}\label{Rem:Unstable-Intrinsic}
	By Lemma~\ref{Lem:Unstable-Char}, the global unstable
	manifold admits the following characterization:
	\begin{align*}
		W^u(x)=\Bigl\{y\in\cB:\;& \forall n\geq 0,~f^{-n}(y)\text{ is well defined and}~
		\limsup_{n\to\infty}\frac1n
		\log|f^{-n}(y)-f^{-n}(x)|
		\leq-\frac{\lambda_0}{4}\Bigr\}.
	\end{align*}
	In particular, $W^u(x)$ is independent of the choice of the sufficiently small parameter $\e$.
\end{Remark}
Local unstable manifolds have uniform $\alpha$-H\"older distortion bounds on each Pesin set $\Lambda_\ell$.
\begin{Lemma}\label{Lem:bounded-distortion}
	Assume that $\e>0$ is sufficiently small.
	For every $\ell\geq1$, there exists a constant $D_\ell>0$ such that, for every $x\in\Lambda_\ell$ and all $y,z\in W_{\loc}^u(x)$, setting
	$$
	\Delta_N(y,z):=\prod_{k=1}^{N}
	\frac{\det\bigl(D_{f^{-k}(y)}f|_{T_{f^{-k}(y)}W_{\loc}^u(f^{-k}(x))}\bigr)}
	{\det\bigl(D_{f^{-k}(z)}f|_{T_{f^{-k}(z)}W_{\loc}^u(f^{-k}(x))}\bigr)},
	\qquad N\geq1,
	$$
	we have the following properties:
	\begin{enumerate}
		\item[(1)] $|\log\Delta_N(y,z)|\leq D_\ell|y-z|^\alpha$ for every $N\geq1$;
		\item[(2)] As $N\to\infty$, $\Delta_N(y,z)$ converges uniformly on $W_{\loc}^u(x)\times W_{\loc}^u(x)$ to a continuous function $\Delta(y,z)$ satisfying $|\log\Delta(y,z)|\leq D_\ell|y-z|^\alpha$ for all $(y,z)\in W_{\loc}^u(x)\times W_{\loc}^u(x)$.
	\end{enumerate}
\end{Lemma}

%======================================================================
\section{Two useful partitions}\label{SEC:Partitions}
%======================================================================

In this section, we first recall the definition and construction of measurable partitions subordinate to the unstable foliation, in particular the decreasing subordinate partition $\eta$ constructed from unstable stacks, as well as the definition of SRB measures, following \cite{BY1,LZ2024}.
We then construct a partition of finite entropy whose past atoms are contained in inner Lyapunov charts.

%----------------------------------------------------------------------
\subsection{Partition subordinate to the unstable foliation}\label{SEC:SRB}
%----------------------------------------------------------------------

Throughout this section, we assume that $(f,\mu)$ satisfies {\rm (H1)--(H3)} and that $\mu$ is ergodic with $\lambda_1>0$.
By {\rm (H1)--(H2)}, the restriction $f|_{\cA}:\cA\to\cA$ is a homeomorphism of the compact metric space $\cA$.
In particular, $(\cA,\sB(\cA),\mu)$ is a Lebesgue probability space modulo completion.

We first recall some standard notation for measurable partitions.
We call $\eta$ a measurable partition of $(\cB,\mu)$ if $\eta$ is a measurable partition of a subset of $\cB$ of full $\mu$-measure.
For a measurable partition $\eta$ of $(\cB,\mu)$, let $\eta(x)$ denote the atom of $\eta$ containing $x$, and let $\{\mu_{\eta(x)}\}$ denote the family of conditional measures of $\mu$ with respect to $\eta$.
Given two measurable partitions $\eta_1$ and $\eta_2$, we write $\eta_1\leq\eta_2$ and say that $\eta_2$ \textit{refines} $\eta_1$ if $\eta_2(x)\subset\eta_1(x)$ for $\mu$-almost every $x\in\cB$.

We write $\eta_1\vee\eta_2:=\{A\cap B:A\in\eta_1,\,B\in\eta_2\}$, $f^{-1}\eta:=\{f^{-1}(A):A\in\eta\}$, and $f\eta:=\{f(A):A\in\eta\}$.
A measurable partition $\eta$ is called \emph{$f$-decreasing} if $\eta\leq f^{-1}\eta$, or equivalently, if $f(\eta(x))\supset\eta(f(x))$ for $\mu$-almost every $x\in\cB$.
For a countable Borel partition $\cP$ of $(\cB,\mu)$, we define its \emph{past} by
$$
\cP^+:=\bigvee_{k\geq0}f^k\cP.
$$
Note that $\cP^+$ is $f$-decreasing and that $y\in\cP^+(x)$ if and only if $f^{-k}(y)\in\cP(f^{-k}(x))$ for every $k\geq0$.

Recall from Section~\ref{SEC:Unstable} that, for every $x\in\Lambda$, $W_{\loc}^u(x)$ and $W^u(x)$ denote the local and global unstable manifolds at $x$, respectively.
We denote by $\nu_x:=\nu_{W^u(x)}$ the induced volume on $W^u(x)$.

\begin{Definition}\label{Def:Subordinate}
	A measurable partition $\eta$ of $(\cB,\mu)$ is said to be \emph{subordinate to $W^u$} if the following properties hold for $\mu$-almost every $x\in\Lambda$:
	\begin{enumerate}
		\item[(1)] $\eta(x)\subset W^u(x)$;
		\item[(2)] $\eta(x)$ contains an open neighborhood of $x$ in the intrinsic topology of $W^u(x)$;
		\item[(3)] $\eta(x)\subset f^N\bigl(W_{\loc}^u(f^{-N}(x))\bigr)$ for some integer $N=N(x)\geq0$.
	\end{enumerate}
\end{Definition}

\begin{Definition}\label{Def:SRB}
	We say that $\mu$ is an \emph{SRB measure} if, for every measurable partition $\eta$ subordinate to $W^u$, the conditional measure $\mu_{\eta(x)}$ is absolutely continuous with respect to $\nu_x$, denoted by $\mu_{\eta(x)}\ll\nu_x$, for $\mu$-almost every $x\in\Lambda$.
\end{Definition}

\begin{Remark}\label{Rem:SRB-equiv}
	By the same argument as in \cite[Lemma~6.1]{LZ2024}, it suffices to require that $\mu_{\eta(x)}\ll\nu_x$ for $\mu$-almost every $x\in\Lambda$ for at least one measurable partition $\eta$ subordinate to $W^u$.
	Moreover, this definition is equivalent to the characterization of SRB measures in terms of conditional measures on unstable stacks given in \cite[Section~7.1]{BY1}.
\end{Remark}

Such subordinate partitions always exist, and we now recall their construction.
This construction goes back to \cite{LS1983}; for its extensions to Banach spaces, see \cite{BY1,LZ2024}.
In particular, we emphasize that the construction in \cite{LZ2024} allows for zero Lyapunov exponents and applies directly to $C^{1+\alpha}$ maps using Theorem~\ref{Thm:Unstable} and Lemma~\ref{Lem:Unstable-Char}.

\begin{Proposition}\label{Prop:Subord-LZ}
	Assume that {\rm (H1)--(H3)} hold and that $\mu$ is ergodic with $\lambda_1>0$.
	Then there exists a measurable partition $\eta$ of $(\cB,\mu)$ with the following properties:
	\begin{enumerate}
		\item[(1)] $\eta$ is subordinate to $W^u$ and is $f$-decreasing;
		\item[(2)] for every Borel set $B\subset\cB$, the map $x\mapsto\nu_x(B\cap\eta(x))$ is finite-valued and measurable;
		\item[(3)] $\bigvee_{n\geq0}f^{-n}\eta$ is the partition into points modulo $\mu$.
	\end{enumerate}
\end{Proposition}

We now briefly recall the construction of this partition.
For every $z\in\cB$ and $r>0$, write $B(z,r):=\{w\in\cB:|w-z|\leq r\}$.

Choose $\ell_0\geq1$ such that $\mu(\Lambda_{\ell_0})>0$, and fix a sufficiently small radius $r_0>0$ depending only on $\ell_0$.
Choose $x_0\in\supp(\mu|_{\Lambda_{\ell_0}})$, so that $\mu(\Lambda_{\ell_0}\cap B(x_0,r))>0$ for every $r>0$.
For each $r\in (0,r_0)$ and each $\kappa \in(1,2)$, define the compact unstable stack
\begin{equation}\label{eq:ustak}
	S(x_0,r,\kappa):=\bigcup_{y\in \Lambda_{\ell_0}\cap B(x_0,r)}\bigl(W_{\loc}^u(y)\cap B(x_0,\kappa r)\bigr).
\end{equation}
When $r_0>0$ is sufficiently small, each plaque $W_{\loc}^u(y)\cap B(x_0,2r)$ ($y\in\Lambda_{\ell_0}\cap B(x_0,r)$) is connected, and any two such plaques are either identical or disjoint (see \cite[Lemmas~4.5--4.7]{LZ2024} and \cite[Lemmas~6.5--6.7]{BY1}).

Set $S:=S(x_0,r,\kappa)$, and let $\xi$ be the measurable partition of $S$ into its plaques $W_{\loc}^u(y)\cap B(x_0,\kappa r)$, where $y\in\Lambda_{\ell_0}\cap B(x_0,r)$.
Set $\widetilde{S}:=\bigcup_{k\geq0}f^k(S)$ and $\xi_k:=\{f^k(W):W\in\xi\}\cup\{\widetilde{S}\setminus f^k(S)\}$ for each $k\geq0$.
By ergodicity, we have $\mu(\widetilde{S})=1$.
Following \cite[Proposition~5.1]{LZ2024} (see also \cite[Proposition~7.10]{BY1}), which combines the backward contraction estimate from Theorem~\ref{Thm:Unstable}{\rm (3)} with a Borel--Cantelli estimate on the boundary of $S$, we obtain that for Lebesgue-almost every $\kappa \in(1,2)$, the measurable partition
$$
\eta:=\bigvee_{k\geq0}\xi_k
$$
satisfies all the conclusions of Proposition~\ref{Prop:Subord-LZ}.

%----------------------------------------------------------------------
\subsection{Partitions adapted to Lyapunov charts and quotient structure}\label{SEC:Aux-Part}
%----------------------------------------------------------------------
Following \cite[Section 2]{LY85} and \cite[Lemma~7.14]{BY1}, we now introduce partitions adapted to Lyapunov charts and describe the quotient structure of $\eta_1:=\eta\vee\eta_2$ inside each atom of $\eta_2$.
Note that, in the presence of zero Lyapunov exponents, points whose backward orbits remain in the same Lyapunov charts need not belong to the same local unstable manifold.

Recall from Section~\ref{SEC:Charts} the Lyapunov charts $\Psi_x:\cB'_x\to\cB$ given by $\Psi_x(v)=x+L_x(v)$, the connecting maps $\tilde{f}_x=\Psi_{f(x)}^{-1}\circ f\circ\Psi_x$, and the balls $\widetilde{B}_x(r)=\{v\in\cB'_x:|v|'_x\leq r\}$.
Recall also the norms $|\cdot|'_x$ on $\cB'_x$ and $\|\cdot\|'_x$ on $\cB$, which satisfy $|L_x^{-1}u|'_x=\|u\|'_x$ for every $u\in\cB$.
For each $x\in\Lambda$ and $\delta\in(0,1)$, define the \emph{center-unstable set} at $x$ by
\begin{align*}
	S_\delta^{cu}(x)
	&:=\Psi_x\Bigl(\bigl\{v\in\widetilde{B}_x(\delta\ell(x)^{-1}):\forall k\geq1,\ \exists v_k\in\widetilde{B}_{f^{-k}(x)}(\delta\ell(f^{-k}(x))^{-1})\text{ with }\tilde{f}_{f^{-k}(x)}^k(v_k)=v\bigr\}\Bigr)\\
	&\phantom{:}=\Bigl\{y\in\cB:\bigl\|f^{-k}(y)-f^{-k}(x)\bigr\|'_{f^{-k}(x)}\leq\delta\ell\bigl(f^{-k}(x)\bigr)^{-1}\ \text{for every }k\geq0\Bigr\},
\end{align*}
where $f^{-k}(y)$ is required to be well defined for every $k\geq1$.
Following \cite[Definition~2.4.1]{LY85}, we say that a measurable partition $\cP$ of $\cA$ is \emph{adapted to $(\{\Psi_x\},\delta)$} if $\cP^+(x)\subset S_\delta^{cu}(x)$ for $\mu$-almost every $x\in\Lambda$, where $ \cP^+=\bigvee_{k\geq0} f^k \cP$.

\begin{Lemma}\label{Lem:Return-Radius}
    Assume that {\rm (H1)--(H4)} hold and that $\mu$ is ergodic.
    Then, for every $\delta\in(0,1)$, there exists a countable Borel partition $\cP$ of $\cA$ modulo $\mu$ with $H_\mu(\cP)<\infty$ that is adapted to $(\{\Psi_x\},\delta)$.
\end{Lemma}
\begin{proof}
	Choose $\ell_0\geq1$ such that $\mu(\Lambda_{\ell_0})>0$.
	Since $f$ is $C^1$ and $\cA$ is compact, we have $\lip(f|_{\cA})<\infty$.
	Let $\tau:\Lambda_{\ell_0}\to\NN$ be the first return time to $\Lambda_{\ell_0}$, defined $\mu$-almost everywhere, and extend it to $\cA$ by setting $\tau(x):=0$ for $x\notin\Lambda_{\ell_0}$.
	Define
	$$
	\rho(x):=\delta\ell_0^{-2}\bigl((\lip(f|_{\cA})+1)e^{2\e}\bigr)^{-\tau(x)}.
	$$
	By Kac's lemma, $\int_{\Lambda_{\ell_0}}\tau\,{\rm d}\mu=1$, and hence
	$$
	\int_{\cA}(-\log\rho)\,{\rm d}\mu
	=-\log\delta+2\log\ell_0+\log\bigl(\lip(f|_{\cA})+1\bigr)+2\e<\infty.
	$$
	Since $\rho(x)\in(0,1)$ and $\overline{\dim}_B\cA<\infty$ by {\rm (H4)}, it follows from \cite[Lemma~7.14]{BY1} that there exists a countable Borel partition $\cP$ of $\cA$ with $H_\mu(\cP)<\infty$ such that $\cP(x)\subset B(x,\rho(x))$ for $\mu$-almost every $x\in\cA$.

	For $\mu$-almost every $x\in\cA$, let $n\geq0$ be the smallest integer such that $x_{-n}:=f^{-n}(x)\in\Lambda_{\ell_0}$, so that $0\leq n<\tau(x_{-n})$.
	For any $y\in\cP^+(x)$, we have $f^{-n}(y)\in\cP^+(x_{-n})\subset\cP(x_{-n})$, and hence $|y-x|\leq(\lip(f|_{\cA})+1)^n\rho(x_{-n})$.
	Since $\ell(x)\leq\ell_0 e^{\e n}$, it follows that
	$$
	\|y-x\|'_x
	\leq\ell(x)|y-x|
	\leq\delta\ell(x)^{-1}\bigl((\lip(f|_{\cA})+1)e^{2\e}\bigr)^{n-\tau(x_{-n})}
	\leq\delta\ell(x)^{-1}.
	$$
	Applying this estimate to $f^{-k}(x)$ for every $k\geq0$ and using $f^{-k}(\cP^+(x))\subset\cP^+(f^{-k}(x))$, we conclude that $\cP^+(x)\subset S_\delta^{cu}(x)$ for $\mu$-almost every $x\in\Lambda$.
\end{proof}

In the absence of zero Lyapunov exponents, for a partition $\cP$ given by the preceding lemma, $\cP^+(x)$ is contained in the local unstable manifold of $x$ for $\mu$-almost every $x$.
This is no longer true in the presence of zero Lyapunov exponents.
We therefore introduce the quotient structure induced by the subordinate partition $\eta$ within the atoms of $\cP^+$.
Recall from Section~\ref{SEC:SRB} the compact unstable stack $S:=S(x_0,r,\kappa)$, the full-measure set $\widetilde{S}:=\bigcup_{k\geq 0}f^k(S)$, and the subordinate partition $\eta=\bigvee_{k\geq 0}\xi_k$.

We first show that for every $y\in S_\delta^{cu}(x)$, there exists a local unstable manifold $W_{x,2\delta}^u(y)$ through $y$, even if $y$ does not belong to $\Lambda$ or even to $\cA$.
Fix $\delta\in(0,\delta_u/4]$.
For each $x\in\Lambda$, $y\in S_\delta^{cu}(x)$, and $k\geq0$, set
$$
y_{-k}:=\Psi_{f^{-k}x}^{-1}(f^{-k}y)
\in\widetilde{B}_{f^{-k}x}(\delta\ell(f^{-k}x)^{-1}).
$$
For each $k\geq1$, define the shifted connecting map
$$
\hat{f}_{-k}:\widetilde{B}_{f^{-k}x}\bigl(3\delta\ell(f^{-k}x)^{-1}\bigr)\to\cB'_{f^{-k+1}x}
\quad \text{by} \quad
\hat{f}_{-k}(w):=\tilde{f}_{f^{-k}x}(y_{-k}+w)-y_{-k+1}.
$$
Since $4\delta\leq\delta_u$, we have $\hat{f}_{-k}(0)=0$, $\lip(\hat{f}_{-k}-D_0\tilde{f}_{f^{-k}x})\leq(4\delta)^\alpha$, and $\Hol_\alpha(D\hat{f}_{-k})\leq\ell(f^{-k}x)^\alpha$.
Write $y_{-k}=y_{-k}^u+y_{-k}^{cs}\in\RR^u\oplus(\RR^c\oplus E^s(f^{-k}x))$.
Applying the graph transform argument to $\{\hat{f}_{-k}\}_{k\geq1}$, we obtain a unique $C^{1+\alpha}$ map (see also \cite[Lemma~2.2.3]{LY85})
$$
g_{x,y}:\bigl\{u\in\RR^u:\|u-y_0^u\|\leq 2\delta\ell(x)^{-1}\bigr\}
\longrightarrow\widetilde{B}_x^{cs}(4\delta\ell(x)^{-1})
$$
whose graph contains $y_0$ and for which $\lip(g_{x,y})\leq1/10$.
Define the corresponding local unstable manifold through $y$ in the Lyapunov chart at $x$ by
$$
W_{x,2\delta}^u(y):=\Psi_x\bigl(\graph(g_{x,y})\bigr)
\subset\Psi_x\bigl(\widetilde{B}_x(4\delta\ell(x)^{-1})\bigr).
$$
Note that $y\in S_\delta^{cu}(x)$ implies $f^{-k}(y)\in  S_\delta^{cu}(f^{-k}x)$ for every $k\geq 1$, hence the family $\big\{W_{f^{-k}x,2\delta}^u(f^{-k}y)\big\}_{k\geq0}$ is well defined and satisfies the following properties:
\begin{enumerate}
	\item[(1)] $f\bigl(W_{f^{-k}x,2\delta}^u(f^{-k}y)\bigr)\supset W_{f^{-k+1}x,2\delta}^u(f^{-k+1}y)$ for every $k\geq1$;
	\item[(2)] for every $z_1,z_2\in W_{x,2\delta}^u(y)$ and every $k\geq0$,
	$$
	\bigl\|f^{-k}z_1-f^{-k}z_2\bigr\|'_{f^{-k}x}
	\leq\bigl(e^{\lambda_0-\e}-(4\delta)^\alpha\bigr)^{-k}\|z_1-z_2\|'_x;
	$$
	\item[(3)] when $y=x$, we have $W_{x,2\delta}^u(x)=W_{2\delta}^u(x)$.
\end{enumerate}
As in Lemma~\ref{Lem:Unstable-Char}, for every $y,z\in S_\delta^{cu}(x)$, we have $z\in W_{x,2\delta}^u(y)$ if and only if
$$\limsup_{n\to \infty} \frac{1}{n} \log |f^{-n}(z)-f^{-n}(y)| \leq -\frac{\lambda_0}{4}.$$
If $y$ and $z$ satisfy the above inequality, we say that their backward orbits are exponentially close with rate $-\lambda_0/4$.
Now assume further that $\delta>0$ satisfies
\begin{equation}\label{eq:L-D-cond}
	\delta<\min\Bigl\{\frac{(2-\kappa)r}{2},~\frac{\delta_u}{4}\Bigr\}.
\end{equation}
Let $\cP$ be a partition adapted to $(\{\Psi_x\},\delta)$ given by Lemma~\ref{Lem:Return-Radius}; by taking its join with the finite partition $\{S\cap\cA,\cA\setminus S\}$, we may assume that $\cP$ refines $\{S\cap\cA,\cA\setminus S\}$.
We define
$$
\eta_2:=\cP^+=\bigvee_{k\geq 0}f^k\cP
\quad\text{and}\quad
\eta_1:=\eta\vee\eta_2.
$$
Then $\eta_1$ and $\eta_2$ are $f$-decreasing measurable partitions of $(\cB,\mu)$ with $\eta_2(x)\subset S_\delta^{cu}(x)$ for $\mu$-almost every $x\in\Lambda$.

\begin{Lemma}\label{Lem:Local-Partition}
	Assume that {\rm (H1)--(H4)} hold and that $\mu$ is ergodic with $\lambda_1>0$.
	Let $\eta_1$ and $\eta_2$ be the partitions defined above.
	Then the following properties hold for $\mu$-almost every $x\in\Lambda$:
	\begin{enumerate}
		\item[(1)] $W_{x,2\delta}^u(y)\cap\eta_2(x)=\eta_1(y)$ for every $y\in\eta_2(x)$;
		\item[(2)] $(f^{-1}\eta_1)(x)=\eta_1(x)\cap(f^{-1}\eta_2)(x)$.
	\end{enumerate}
\end{Lemma}
\begin{proof}
	Fix $x\in\Lambda\cap\widetilde{S}$ such that $\eta_2(x)\subset S_\delta^{cu}(x)$ and $\eta_2(fx)\subset S_\delta^{cu}(fx)$.
	The set of such points has full $\mu$-measure.
	We first prove {\rm (1)}.	
	Fix $y\in\eta_2(x)$ and let $z\in W_{x,2\delta}^u(y)\cap\eta_2(x)$.
	For every $k\geq0$, since $\cP$ refines $\{S\cap\cA,\cA\setminus S\}$, the points $f^{-k}y$ and $f^{-k}z$ are either both in $S$ or both outside $S$.
	If $f^{-k}y,f^{-k}z\in S$, then there exists $p\in\Lambda_{\ell_0}\cap B(x_0,r)$ such that $f^{-k}y\in W_{\loc}^u(p)$.
	Since $z\in W_{x,2\delta}^u(y)$, a standard argument shows that $f^{-k}z\in W_{\loc}^u(p)\cap S$ as well.
	Consequently, $z\in\eta(y)$, and hence $z\in\eta_1(y)$.
	This proves that $W_{x,2\delta}^u(y)\cap\eta_2(x)\subset\eta_1(y)$.
	
	Conversely, for each $z\in\eta_1(y)=\eta(y)\cap\eta_2(x)$, we show that $z\in W_{x,2\delta}^u(y)$.
	Since $x\in\widetilde{S}$, there exists an integer $N\geq0$ such that $f^{-N}x\in S$.
	Hence there exists $p\in\Lambda_{\ell_0}\cap B(x_0,r)$ such that $f^{-N}y$ and $f^{-N}z$ are both in $W_{\loc}^u(p)\cap B(x_0,\kappa r)$.
	Note that both $y$ and $z$ belong to $S_\delta^{cu}(x)$.
	Combining these two facts, we see that, under backward iteration, $y$ and $z$ remain in the same controlled Pesin neighborhoods and their distance decreases exponentially with rate $-\lambda_0/4$.
	It follows that $z\in W_{x,2\delta}^u(y)$.
	Therefore, $W_{x,2\delta}^u(y)\cap\eta_2(x)=\eta_1(y)$, which proves {\rm (1)}.
	
	Since $f^{-1}\eta_1$ refines both $\eta_1$ and $f^{-1}\eta_2$, we have $(f^{-1}\eta_1)(x)\subset\eta_1(x)\cap(f^{-1}\eta_2)(x)$.
	For the reverse inclusion, let $z\in\eta_1(x)\cap(f^{-1}\eta_2)(x)$.
	Then $f(z)\in\eta_2(fx)\subset S_\delta^{cu}(fx)$.
	By {\rm (1)}, $z\in W_{x,2\delta}^u(x)$, so the distance between $f^{-n}z$ and $f^{-n}x$ decreases exponentially with rate $-\lambda_0/4$.
	It follows from {\rm (1)} that $f(z)\in W_{fx,2\delta}^u(fx)\cap\eta_2(fx)=\eta_1(fx)$.
	Hence $z\in(f^{-1}\eta_1)(x)$.
\end{proof}

%======================================================================
\section{Unstable holonomy in local center-unstable sets}\label{SEC:CU}
%======================================================================

In this section, we construct a transverse distance to the unstable foliation within local center-unstable sets, for which we need the Lipschitz continuity of unstable holonomy maps.
This distance will be used to estimate the entropy in the transverse direction $\eta_2/\eta_1$.
For later use, we first state the main result of this section.
Throughout this section, we assume that the center subspace is nontrivial, i.e., $d_c\geq1$, since otherwise the following discussion is unnecessary.

We first recall the setting of Sections~\ref{SEC:Charts}--\ref{SEC:Partitions}.
Assume that {\rm (H1)--(H4)} hold and that $\mu$ is ergodic with $\lambda_1>0$.
Let $\lambda_0>0$ be defined as in \eqref{eq:lambda0}, and fix $0<\e\ll\lambda_0$.
This choice determines the Lyapunov norms $\|\cdot\|'_x$, the Lyapunov charts $\{\Psi_x\}_{x\in\Lambda}$, the tempered function $\ell$, the constant $\delta_1>0$, and the Pesin sets $\{\Lambda_\ell\}_{\ell\geq1}$ in Lemmas~\ref{Lem:Lyap-Norm} and~\ref{Lem:Lyap-Charts}, as well as the local unstable manifolds $W_\delta^u(x)$ ($0<\delta\leq\delta_u$) in Section~\ref{SEC:Unstable}.
Let $S:=S(x_0,r,\kappa)$ be the compact unstable stack over $\Lambda_{\ell_0}\cap B(x_0,r)$ (see \eqref{eq:ustak}), and let $\eta$ be the $f$-decreasing measurable partition subordinate to $W^u$ constructed using $S$.
By Lemma~\ref{Lem:Return-Radius}, for every $\delta>0$, there exists a countable Borel partition of finite entropy adapted to $(\{\Psi_x\},\delta)$.

\begin{Proposition}\label{Prop:Quotient-Coord}
	There exist a compact set $B\subset\Lambda_{\ell_0}\cap B(x_0,r)$ with $\mu(B)>0$, a number $\delta>0$ satisfying \eqref{eq:L-D-cond}, a continuous map $\tau:B\to\RR^{d_c}$, and a constant $N\geq1$ with the following properties.
	Let $\cQ$ be any countable Borel partition of $\cA$ with $H_\mu(\cQ)<\infty$ that is adapted to $(\{\Psi_x\},\delta)$ and refines both $\{S\cap\cA,\cA\setminus S\}$ and $\{B,\cA\setminus B\}$.
	Set $\eta_2:=\cQ^+$ and $\eta_1:=\eta\vee\eta_2$.
	Then the following properties hold for $\mu$-almost every $x\in B$:
	\begin{enumerate}
		\item[(1)] for every $y,z\in\eta_2(x)$,
		$$
		\tau(y)=\tau(z)
		\quad\Longleftrightarrow\quad
		\eta_1(y)=\eta_1(z);
		$$
		\item[(2)] for every integer $m\geq1$ such that $f^m(x)\in B$ and every $y\in(f^{-m}\eta_2)(x)$,
		$$
		\|\tau(f^m(y))-\tau(f^m(x))\|
		\leq N^2 e^{3\e m}\,\|\tau(y)-\tau(x)\|,
		$$
		where $\|\cdot\|$ denotes the Euclidean norm on $\mathbb{R}^{d_c}$.
	\end{enumerate}
\end{Proposition}
Only the statement of this proposition will be used in the subsequent applications.
Unlike in finite-dimensional manifolds, the transverse directions to $W^u$ in $\cB$ are infinite-dimensional, which leads to serious difficulties.
To overcome these difficulties, we construct center-unstable manifolds and rely on Brown's analysis \cite{Brown} of the regularity of unstable holonomy maps within these manifolds.

\subsection{Local center-unstable manifolds}\label{SEC:Graph-Transform}

To study $C^{1+\alpha}$ finite-dimensional systems on $\RR^{cu}$, we introduce rescaled Lyapunov charts.
Recall the standard Lyapunov charts $\{\Psi_x\}_{x\in\Lambda}$ constructed in Section~\ref{SEC:Charts} and the constant $\delta_1$ given by Lemma~\ref{Lem:Lyap-Charts}.
For each $x\in\Lambda$ and $\delta_0\in(0,\delta_1/3]$, define the rescaled Lyapunov chart $\Phi_x:=\Phi_{x,\delta_0}:\cB'_x\to\cB$ and the corresponding lifted map $F_x:\cB'_x\to\cB'_{f(x)}$ by
$$\Phi_x(v):=x+\delta_0\ell(x)^{-1}L_x(v)=\Psi_x\big((\delta_0\ell(x)^{-1})\cdot v\big),\quad F_x:=\Phi_{f(x)}^{-1}\circ f\circ \Phi_x.$$
%that the confinement condition $\|y-x\|'_x\leq\delta\ell(x)^{-1}$ in Section~\ref{SEC:Aux-Part} is equivalent to $|\Phi_x^{-1}(y)|'_x\leq\delta/\delta_0$.
Throughout this section, we endow $\cB'_x=\RR^{cu}\oplus E^s(x)$ with the norm
\begin{equation}\label{eq:enorm}
	|(v_{cu},v_s)|_x^{\mathrm{e}}:=\max\{\|v_{cu}\|,\|v_s\|_x^s\},
\end{equation}
where $\|\cdot\|$ denotes the standard Euclidean norm on $\RR^{cu}=\RR^u\oplus\RR^c$.
Note that $|v|'_x\leq |v|_x^{\mathrm{e}}\leq\sqrt{2}\,|v|'_x$ for every $v\in\cB'_x$.

Throughout this section, all norms, operator norms, and H\"older seminorms are taken with respect to $\|\cdot\|$ on $\RR^{cu}$, $\|\cdot\|_x^s$ on $E^s(x)$, and $|\cdot|_x^{\mathrm{e}}$ on $\cB'_x$.
Rescaling by $\delta_0\ell(x)^{-1}$, we obtain the following corollary directly from Lemmas~\ref{Lem:Lyap-Norm} and~\ref{Lem:Lyap-Charts}.
\begin{Corollary}\label{Cor:Charts}
	For every $\delta_0\in(0,\delta_1/3]$ and every $x\in\Lambda$, the map $F_x:\cB'_x\to\cB'_{f(x)}$ takes the form
	$$
	F_x(v_{cu},v_s)=\big(A_x^{cu}v_{cu},\,A_x^sv_s\big)+N_x(v_{cu},v_s),
	$$
	where:
	\begin{enumerate}
		\item[(1)] $A_x^{cu}:\RR^{cu}\to\RR^{cu}$ and $A_x^s:E^s(x)\to E^s(f(x))$ are linear maps with $A_x^{cu}(\RR^u)=\RR^u$, $A_x^{cu}(\RR^c)=\RR^c$;
		\item[(2)] $m(A_x^{cu})\geq e^{-2\e}$, $m(A_x^{cu}|_{\RR^u})\geq e^{\lambda_0-2\e}$, $\|A_x^{cu}|_{\RR^u}\|\leq e^{\lambda_1+2\e}$, and $e^{-2\e}\leq m(A_x^{cu}|_{\RR^c})\leq \|A_x^{cu}|_{\RR^c}\|\leq e^{2\e}$;
		\item[(3)] $\|A_x^s\|\leq e^{-\lambda_0+2\e}$, $N_x(0)=0$, and $D_0N_x=0$;
		\item[(4)] on the set $\{v\in\cB'_x:|v|_x^{\mathrm{e}}<3\}$, we have $\Hol_\alpha(DN_x)\leq\sqrt{2}\,e^\e\delta_0^\alpha$.
	\end{enumerate}
\end{Corollary}
We next construct local $C^{1+\alpha}$ center-unstable plaques $P_x^{cu}$ without requiring invertibility on the infinite-dimensional stable subspace $E^s(x)$.
For related $C^{1+\alpha}$ invariant manifold results in Banach spaces, see \cite{LL2010,LM2020}.
Our proof follows the graph transform method of \cite[Proposition~10]{LM2020} (see also \cite[Chapter~5]{HPS77}), using a smooth cutoff only on the finite-dimensional space $\RR^{cu}$.
Since $0<\e\ll\lambda_0$, we may assume that $(4+2\alpha)\e<\lambda_0$.
\begin{Lemma}\label{Lem:Geo-Graph}
	There exist $\delta_{cu}\in(0,\delta_1/3]$ and $C>0$ such that, for every $\delta_0\in(0,\delta_{cu}]$ and every $x\in\Lambda$, there exist a $C^{1+\alpha}$ map $h_x^{cu}:\RR^{cu}\to E^s(x)$ and a global $C^{1+\alpha}$ diffeomorphism $G_x:\RR^{cu}\to\RR^{cu}$ satisfying the following properties:
	\begin{enumerate}
		\item[(1)] For every $x\in\Lambda$, the following estimates hold on $\RR^{cu}$:
		$$
		h_x^{cu}(0)=0,\quad D_0h_x^{cu}=0,\quad \sup_{v\in\RR^{cu}}\|h_x^{cu}(v)\|_x^s\leq\frac{1}{10},\quad \sup_{v\in\RR^{cu}}\|D_vh_x^{cu}\|\leq\frac{1}{10},\quad \Hol_\alpha(Dh_x^{cu})\leq1;
		$$
		\item[(2)] For every $x\in\Lambda$, $G_x(0)=0$ and the following estimates hold on $\RR^{cu}$:
		\begin{align*}
			\|G_x-A_x^{cu}\|_\infty+\|DG_x-A_x^{cu}\|_\infty+\Hol_\alpha(DG_x)&\leq C\delta_0^\alpha,\\
			\|G_x^{-1}-(A_x^{cu})^{-1}\|_\infty+\|DG_x^{-1}-(A_x^{cu})^{-1}\|_\infty+\Hol_\alpha(DG_x^{-1})&\leq C\delta_0^\alpha;
		\end{align*}
		\item[(3)] For every $x\in\Lambda$ and every $v\in\RR^{cu}$ with $\|v\|\leq1$, we have
		$$
		F_x\bigl(v,\,h_x^{cu}(v)\bigr)=\Bigl(G_x(v),\,h_{f(x)}^{cu}\bigl(G_x(v)\bigr)\Bigr).
		$$
		\item[(4)] Set $P_x^{cu}:=\Phi_x\bigl(\{(v,h_x^{cu}(v)):\|v\|<1\}\bigr)$.
		Then $y\in P_x^{cu}$ if $f^{-k}(y)$ is well defined for every $k\geq0$ and
		$$
		|\Phi_{f^{-k}(x)}^{-1}(f^{-k}(y))|_{f^{-k}(x)}^{\mathrm{e}}\leq1/8,~~~~\forall k\geq0.
		$$
	\end{enumerate}
\end{Lemma}
Note that $P_x^{cu}\subset \cB$ for every $x\in \Lambda$ and Item~{\rm (3)} implies the following local invariance property:
$$F_x\Big( \big\{\big(v,h_x^{cu}(v)\big):\|v\|\leq 1\big\}\Big) \subset \big\{\big(u,h_{f(x)}^{cu}(u)\big):u\in \RR^{cu}\big\}.$$
In fact, we have the following more precise invariance property.
\begin{Remark}\label{Rem:CU-Back}
	For each $x\in\Lambda$, define the parametrization $\sigma_x:\RR^{cu}\to\cB$ by $\sigma_x(v):=\Phi_x\bigl(v,h_x^{cu}(v)\bigr)$.
	For $0<r\leq1$, set $P_x^{cu}(r):=\sigma_x(\{v\in\RR^{cu}:\|v\|<r\})$, so that $P_x^{cu}=P_x^{cu}(1)$.
	By Lemma~\ref{Lem:Geo-Graph}{\rm (3)}, we have
	$$
	f\bigl(\sigma_x(v)\bigr)=\sigma_{f(x)}\bigl(G_x(v)\bigr),
	\qquad \forall v\in\RR^{cu}\ \text{with }\|v\|\leq1.
	$$
	Moreover, $G_x(0)=0$ and hence $G_x^{-1}(0)=0$.
	By Corollary~\ref{Cor:Charts}{\rm (2)} and Lemma~\ref{Lem:Geo-Graph}{\rm (2)}, taking $\delta_0$ sufficiently small, we have
	$$
	\sup_{v\in\RR^{cu}}\|D_v(G_x^{-1})\| \leq\|(A_x^{cu})^{-1}\|+C\delta_0^\alpha\leq e^{2\e}+C\delta_0^\alpha\leq e^{3\e}.
	$$
	For every $0<r\leq1$ and every $v\in\RR^{cu}$ with $\|v\|<e^{-3\e}r$, we have $\|G_x^{-1}(v)\|\leq e^{3\e}\|v\|<r$, and hence $f\bigl(\sigma_x(G_x^{-1}(v))\bigr)=\sigma_{f(x)}(v)$.
	By the injectivity of $f$ in {\rm (H1)}, for every $p=\sigma_{f(x)}(v)\in P_{f(x)}^{cu}(e^{-3\e}r)$, the point $f^{-1}(p)$ is well defined and satisfies
	$$
	f^{-1}(p)=f^{-1}\bigl(\sigma_{f(x)}(v)\bigr)=\sigma_x\bigl(G_x^{-1}(v)\bigr)\in P_x^{cu}(r).
	$$
	In particular, $P_{f(x)}^{cu}(e^{-3\e}r)\subset f\bigl(P_x^{cu}(r)\bigr)$ for every $0<r\leq1$.
\end{Remark}

\begin{proof}[Proof of Lemma \ref{Lem:Geo-Graph}]
	We give an outline of the proof, leaving the details to the standard graph transform argument; see \cite[Proposition~10]{LM2020}.	
    Fix a smooth cutoff function $\rho:\RR^{cu}\to[0,1]$ such that $\rho\equiv1$ on $\{v\in\RR^{cu}:\|v\|\leq1\}$ and $\rho\equiv0$ on $\{v\in\RR^{cu}:\|v\|\geq2\}$.
    
	For each $x\in\Lambda$, let $\cH_x$ be the space of $C^{1+\alpha}$ maps $h:\RR^{cu}\to E^s(x)$ satisfying the five conditions in Item~{\rm (1)}, equipped with the supremum norm $\|h\|_\infty:=\sup_{v\in\RR^{cu}}\|h(v)\|_x^s$.
	By the uniform bounds on the derivatives and their H\"older seminorms, $\cH_x$ is complete with respect to this norm.
	Write $N_x=(N_x^{cu},N_x^s)$ according to the splitting $\cB'_{f(x)}=\RR^{cu}\oplus E^s(f(x))$.
	For $h\in\cH_x$, define
	$$
	G_h(v):=A_x^{cu}v+\rho(v)N_x^{cu}(v,h(v)),\qquad Q_h(v):=A_x^s h(v)+\rho(v)N_x^s(v,h(v)),
	$$
	and set $\cT_x h:=Q_h\circ G_h^{-1}:\RR^{cu}\to E^s(f(x))$.
    Since $\{v:\rho(v)\neq 0\}\subset\{v\in\RR^{cu}:\|v\|\leq2\}$ and $\|h\|_\infty\leq1/10$, we have $|(v,h(v))|_x^{\mathrm{e}}<3$ for every $\|v\|\leq 2$.
    By Corollary~\ref{Cor:Charts}{\rm (3)--(4)} and the bounds in Item~{\rm (1)}, if $\delta_0$ is sufficiently small, then $G_h:\RR^{cu}\to\RR^{cu}$ is a global $C^{1+\alpha}$ diffeomorphism, and hence $\cT_x h=Q_h\circ G_h^{-1}$ is well defined.
    Moreover, there exists a constant $C>0$, independent of $x$, $\delta_0$, and $h\in\cH_x$, such that $G_h$ and $G_h^{-1}$ satisfy the estimates in Item~{\rm (2)} and the following estimate holds on $\RR^{cu}$:
    $$\|Q_h-A_x^s h\|_\infty+\|DQ_h-A_x^s Dh\|_\infty+\Hol_\alpha\bigl(D(Q_h-A_x^s h)\bigr)\leq C\delta_0^\alpha.$$
    Note that $A_x^s$ need not be invertible.
   
	Unlike in the expanding case of \cite[Proposition~10]{LM2020}, the norm $\|(A_x^{cu})^{-1}\|$ may exceed $1$, although it is bounded by $e^{2\e}$.
	However, we have the bunching condition
	$$
	\|A_x^s\|\cdot\|(A_x^{cu})^{-1}\|^{1+\alpha}\leq e^{-\lambda_0+2\e}\,e^{2(1+\alpha)\e}=e^{-\lambda_0+(4+2\alpha)\e}<1.
	$$
	Together with $\|A_x^s\|\leq e^{-\lambda_0+2\e}<1$, this ensures that, for $\delta_0$ sufficiently small, $\cT_x$ maps $\cH_x$ into $\cH_{f(x)}$ and is uniformly contracting in the supremum norm, by the same estimates as in \cite[Proposition~10]{LM2020}.
	
	For the fixed cutoff function $\rho$, applying the Banach fixed-point theorem to the graph transform along each orbit $\{f^n(x)\}_{n\in\ZZ}$ yields a unique invariant family $\{h_x^{cu}\}_{x\in\Lambda}$ with $h_x^{cu}\in\cH_x$, which satisfies Item~{\rm (1)}.
	Setting $G_x:=G_{h_x^{cu}}$ immediately gives Item~{\rm (2)}.
	Since $\rho\equiv1$ on $\{v\in\RR^{cu}:\|v\|\leq1\}$, the fixed-point identity $h_{f(x)}^{cu}(G_x(v))=Q_{h_x^{cu}}(v)$ yields Item~{\rm (3)}.

	To prove Item~{\rm (4)}, write $x_{-k}:=f^{-k}(x)$, $y_{-k}:=f^{-k}(y)$, and $(v_{-k},s_{-k}):=\Phi_{x_{-k}}^{-1}(y_{-k})$ for $k\geq0$.
	By assumption, $\|v_{-k}\|\leq1/8$ and $\|s_{-k}\|_{x_{-k}}^s\leq1/8$ for all $k\geq0$ (see Section~\ref{SEC:Charts} for the definition of the Lyapunov norm $\|\cdot\|_x^s$ on $E^s(x)$).
	For simplicity, for every $k\geq 0$ we replace the subscript $x_{-k}$ by $-k$ in all maps and norms along this backward orbit, writing 
	$$
	h_{-k}^{cu}:=h_{x_{-k}}^{cu},\quad
	F_{-k}:=F_{x_{-k}},\quad
	G_{-k}:=G_{x_{-k}},\quad
	N_{-k}:=N_{x_{-k}},\quad
	\|\cdot\|_{-k}^s:=\|\cdot\|_{x_{-k}}^s,\quad
	|\cdot|_{-k}^{\mathrm{e}}:=|\cdot|_{x_{-k}}^{\mathrm{e}}.
	$$
	Since $\|v_{-k-1}\|\leq1/8<1$, Item~{\rm (3)} gives
	$$
	F_{-k-1}\bigl(v_{-k-1},~h_{-k-1}^{cu}(v_{-k-1})\bigr)
	=\bigl(\tilde{v}_{-k},~h_{-k}^{cu}(\tilde{v}_{-k})\bigr),
	$$
	where $\tilde{v}_{-k}:=G_{-k-1}(v_{-k-1})$, while $F_{-k-1}(v_{-k-1},s_{-k-1})=(v_{-k},s_{-k})$.
	By Corollary~\ref{Cor:Charts}{\rm (3)--(4)}, we have
	$$
	\sup\big\{\|D_w N_{-k-1}\|:|w|_{-k-1}^{\mathrm{e}}\leq1/8 \big\}
	\leq\sqrt{2}\,e^\e\delta_0^\alpha.
	$$
	Note that $|(v_{-k-1},s_{-k-1})|_{-k-1}^{\mathrm{e}}\leq1/8$ and $\bigl|(v_{-k-1},h_{-k-1}^{cu}(v_{-k-1}))\bigr|_{-k-1}^{\mathrm{e}}\leq1/8$.
	Therefore, we have
	\begin{align*}
		\|v_{-k}-\tilde{v}_{-k}\| \leq\sqrt{2}\,e^\e\delta_0^\alpha\,\|s_{-k-1}-h_{-k-1}^{cu}(v_{-k-1})\|_{-k-1}^s
	\end{align*}
	and
	$$\|s_{-k}-h_{-k}^{cu}(\tilde{v}_{-k})\|_{-k}^s \leq\bigl(e^{-\lambda_0+2\e}+\sqrt{2}\,e^\e\delta_0^\alpha\bigr)\|s_{-k-1}-h_{-k-1}^{cu}(v_{-k-1})\|_{-k-1}^s. $$
	Together with $\|Dh_{-k}^{cu}\|_\infty\leq1/10$, these estimates give
	\begin{align*}
		\|s_{-k}-h_{-k}^{cu}(v_{-k})\|_{-k}^s
		&\leq\|s_{-k}-h_{-k}^{cu}(\tilde{v}_{-k})\|_{-k}^s+\frac{1}{10}\|v_{-k}-\tilde{v}_{-k}\|\\
		&\leq\Bigl(e^{-\lambda_0+2\e}+\frac{11}{10}\sqrt{2}\,e^\e\delta_0^\alpha\Bigr)\|s_{-k-1}-h_{-k-1}^{cu}(v_{-k-1})\|_{-k-1}^s.
	\end{align*}
	Choosing $\delta_0:=\delta_0(\alpha,\varepsilon)$ sufficiently small, we may assume that 
	$$e^{-\lambda_0+2\e}+\frac{11}{10}\sqrt{2}\,e^\e\delta_0^\alpha<1.$$
	Since $\|s_{-k}-h_{-k}^{cu}(v_{-k})\|_{-k}^s<1$ for all $k\geq 0$, iterating the preceding inequality yields
	$$
	\|s_0-h_0^{cu}(v_0)\|_0^s
	\leq\Bigl(e^{-\lambda_0+2\e}+\frac{11}{10}\sqrt{2}\,e^\e\delta_0^\alpha\Bigr)^k
	\longrightarrow 0 \qquad \text{as } k\to\infty.
	$$
	Consequently, $s_0=h_0^{cu}(v_0)=h_x^{cu}(v_0)$, and hence $y=\Phi_x(v_0,s_0)\in P_x^{cu}$, proving Item~{\rm (4)}.
\end{proof}

%----------------------------------------------------------------------
\subsection{Lipschitz continuity of unstable holonomies}\label{SEC:Holonomy}
%----------------------------------------------------------------------

We next apply Brown's holonomy theorem \cite[Corollary~2.3]{Brown} to the finite-dimensional diffeomorphisms $G_x^{-1}$ on $\RR^{cu}=\RR^u\oplus\RR^c$.
We first introduce the transverse disks used to define unstable holonomy maps.
For each $x\in\Lambda$, set
$$
P_x^c:=P_x^{cu}\cap\Phi_x\bigl(\RR^c\oplus E^s(x)\bigr)
=\Phi_x\Bigl(\Bigl\{\bigl((0,v_c),h_x^{cu}(0,v_c)\bigr):v_c\in\RR^c,~~\|v_c\|<1\Bigr\}\Bigr).
$$
For $\Upsilon>0$, a $C^{1+\alpha}$ map $\psi:\RR^c\to\RR^u$ is called \emph{$\Upsilon$-admissible} if
$$
\|\psi(0)\|\leq\frac{1}{4},\quad
\sup_{v\in\RR^c}\|D_v\psi\|\leq\frac{1}{3},\quad
\text{and}\quad \Hol_\alpha(D\psi)\leq\Upsilon.
$$
Note that if $\psi$ is $\Upsilon$-admissible and $v_c\in\RR^c$ with $\|v_c\|<1/3$, we have $\|\psi(v_c)\|\leq\|\psi(0)\|+(\|v_c\|/3)\leq 13/36$, and hence $\|(\psi(v_c),v_c)\|<1/2$.
By taking $\delta_0$ smaller if necessary, we obtain the following lemma.

\begin{Lemma}\label{Lem:Geo-Brown}
	For every $\Upsilon>0$, there exists a constant $L=L(\Upsilon)\geq1$ with the following property.
	Let $x\in\Lambda$ and let $K\subset P_x^{cu}$ be a $d_c$-dimensional $C^{1+\alpha}$ disk of the form
	$$
	K=\Phi_x\Bigl(\Bigl\{\big((\psi(v_c),v_c),~h_x^{cu}(\psi(v_c),v_c)\big):\|v_c\|<\frac{1}{3}\Bigr\}\Bigr),
	$$
	where $\psi:\RR^c\to\RR^u$ is $\Upsilon$-admissible.
	Suppose that $z_1,z_2\in P_x^c$ and $q_1,q_2\in K$ have well-defined backward orbits satisfying
	\begin{equation}\label{eq:hol-conf}
		\bigl|\Phi_{f^{-k}(x)}^{-1}(f^{-k}(w))\bigr|_{f^{-k}(x)}^{\mathrm{e}}\leq\frac{1}{8},
		\quad \forall k\geq0,\ w\in\{z_1,z_2,q_1,q_2\}
	\end{equation}
	and for $i=1,2$
	\begin{equation}\label{eq:hol-exp}
		\limsup_{k\to\infty}\frac{1}{k}\log\bigl|f^{-k}(z_i)-f^{-k}(q_i)\bigr|\leq-\frac{\lambda_0}{4}.
	\end{equation}
	Then, we have
	$$
	L^{-1}\,\bigl|\Phi_x^{-1}(z_1)-\Phi_x^{-1}(z_2)\bigr|'_x
	\leq\bigl|\Phi_x^{-1}(q_1)-\Phi_x^{-1}(q_2)\bigr|'_x
	\leq L\,\bigl|\Phi_x^{-1}(z_1)-\Phi_x^{-1}(z_2)\bigr|'_x.
	$$
\end{Lemma}
\begin{proof}
	Fix $x\in\Lambda$. For simplicity, for each $n\in\ZZ$, set
	$$
	H_n:=G_{f^{-n-1}(x)}^{-1}:\RR^u\oplus\RR^c\longrightarrow\RR^u\oplus\RR^c,
	\quad
	A_n:=\bigl(A_{f^{-n-1}(x)}^{cu}\bigr)^{-1}.
	$$
	Fix $\beta\in(0,\alpha)$ and $0<\theta<\bar\theta<\min\{\beta,\lambda_0/\lambda_1\}$.
	The following estimates hold for all $x\in\Lambda$ and $n\in\ZZ$:
	\begin{enumerate}
		\item[(1)] By Corollary~\ref{Cor:Charts}{\rm (1)--(2)}, each $A_n$ preserves the orthogonal splitting $\RR^u\oplus\RR^c$ and satisfies
		$$
		e^{-\lambda_1-2\e}\leq m(A_n|_{\RR^u})\leq\|A_n|_{\RR^u}\|\leq e^{-\lambda_0+2\e},
		\qquad
		e^{-2\e}\leq m(A_n|_{\RR^c})\leq\|A_n|_{\RR^c}\|\leq e^{2\e}.
		$$	
		\item[(2)] By Lemma~\ref{Lem:Geo-Graph}{\rm (2)}, we have $H_n(0)=0$ and $\|H_n-A_n\|_\infty+\|DH_n-A_n\|_\infty+\Hol_\alpha(DH_n)\leq C\delta_0^\alpha$.
		
		\item[(3)] Set $D_1:=\{(0,v_c):\|v_c\|<1/3\}$ and $D_2:=\{(\psi(v_c),v_c):\|v_c\|<1/3\}$.
		Since $\psi$ is $\Upsilon$-admissible, both $D_1$ and $D_2$ are $d_c$-dimensional $C^{1+\beta}$ embedded submanifolds without boundary, with $\Hol_\beta(D\psi)\leq\max\{\Upsilon,1\}$.
		Moreover, for $i=1,2$, we have $\diam(D_i)<1$ and $\|v_c\|\geq3\|v_u\|$ for every $(v_u,v_c)\in TD_i$.
		Note that $0\in D_1$ and $\|\psi(0)\|\leq 1/4$.
	\end{enumerate}
	
	Therefore, for $\e,\delta_0>0$ sufficiently small, the sequence $(H_n)_{n\in\ZZ}$ and the transverse disks $D_1,D_2$ satisfy all the hypotheses in \cite[\S2]{Brown}.
	By \cite[Proposition~2.1]{Brown}, $(H_n)_{n\in\ZZ}$ admits invariant strong stable and center foliations $\{W_0^s(v)\}_{v\in\RR^{cu}}$ and $\{W_0^c(v)\}_{v\in\RR^{cu}}$ of $\RR^u\oplus\RR^c$.
	Writing $H_0^{(k)}:=H_{k-1}\circ\cdots\circ H_0$ for $k\geq1$ and $H_0^{(0)}:=\Id$, then for every $u_1\in W_0^s(v_1)$ and $u_2\in W_0^c(v_2)$ we have
	$$
	\|H_0^{(k)}(u_1)-H_0^{(k)}(v_1)\|\leq e^{(-\lambda_0+4\e)k}\|u_1-v_1\|,
	\qquad
	\|H_0^{(k)}(u_2)-H_0^{(k)}(v_2)\|\geq e^{-4\e k}\|u_2-v_2\| 
	$$
	for every $k\geq0$.
	Moreover, by \cite[Corollary~2.3]{Brown} (see also \cite[\S4]{Brown}), the strong stable holonomy map $h_{D_1,D_2}:D_1\to D_2$, which sends each $v\in D_1$ to the unique point in $W_0^s(v)\cap D_2$, is $L_0$-bi-Lipschitz with respect to the Euclidean norm $\|\cdot\|$, where $L_0=L_0(\Upsilon)\geq1$ is independent of $x\in\Lambda$ and $\psi$.
	
	Let $z_1,z_2\in P_x^c$ and $q_1,q_2\in K$ satisfy \eqref{eq:hol-conf}--\eqref{eq:hol-exp}.
	We show that the $\RR^{cu}$-coordinates of $z_i$ and $q_i$ in the rescaled Lyapunov chart lie on the same strong stable leaf of $(H_n)_{n\in\ZZ}$ for $i=1,2$.
	By \eqref{eq:hol-conf} and Lemma~\ref{Lem:Geo-Graph}{\rm (4)}, for every $k\geq0$ and $i=1,2$, we can write
	$$
	\Phi_{f^{-k}(x)}^{-1}(f^{-k}(z_i))=\bigl(v_k^{i},~h_k(v_k^{i})\bigr),
	\quad
	\Phi_{f^{-k}(x)}^{-1}(f^{-k}(q_i))=\bigl(u_k^{i},~h_k(u_k^{i})\bigr),
	~~\text{where}~~ h_k:=h_{f^{-k}(x)}^{cu},
	$$
	with $\|v_k^{i}\|,\|u_k^{i}\|\leq1/8<1$.
	By the definition of $H_k$ and Lemma~\ref{Lem:Geo-Graph}{\rm (3)}, we have $v_{k+1}^{i}=H_k(v_k^{i})$ and $u_{k+1}^{i}=H_k(u_k^{i})$.
	Consequently, $v_k^i=H_0^{(k)}(v_0^i)$ and $u_k^i=H_0^{(k)}(u_0^i)$ for every $k\geq0$.
    By Lemma~\ref{Lem:Lyap-Norm}{\rm (3)}, \eqref{eq:hol-exp}, and $\ell(f^{-k}(x))\leq e^{\e k}\ell(x)$, we obtain
    $$
    \limsup_{k\to\infty}\frac{1}{k}\log\|v_k^i-u_k^i\|
    \leq \limsup_{k\to\infty}\frac{1}{k}\log\Bigl(\frac{\sqrt{2}}{\delta_0}\,\ell(f^{-k}(x))^2\,\bigl|f^{-k}(z_i)-f^{-k}(q_i)\bigr|\Bigr)
    \leq 2\e-\frac{\lambda_0}{4}<-4\e.
    $$
    Therefore, $u_0^i\in W_0^s(v_0^i)$ for $i=1,2$.
    Since $\|v_0^i\|,\|u_0^i\|\leq1/8$, we have $v_0^i\in D_1$ and $u_0^i\in D_2$, and hence $u_0^i=h_{D_1,D_2}(v_0^i)$ for $i=1,2$.
    Since $h_{D_1,D_2}$ is $L_0$-bi-Lipschitz, we obtain
    \begin{equation}\label{eq:hu}
    	L_0^{-1}\|v_0^1-v_0^2\|\leq \|u_0^1-u_0^2\|\leq L_0\|v_0^1-v_0^2\|.
    \end{equation}
    Recall that $|(w_u,w_c,w_s)|'_x=\max\{\|w_u\|,\|w_c\|,\|w_s\|_x^s\}$ and $\|Dh_x^{cu}\|_\infty\leq1/10$.
    Since $v_0^1,v_0^2\in D_1\subset\{0\}\times\RR^c$, the norm of the $E^s(x)$-component of $\Phi_x^{-1}(z_1)-\Phi_x^{-1}(z_2)$ is bounded by $\|v_0^1-v_0^2\|/10$, and hence $\bigl|\Phi_x^{-1}(z_1)-\Phi_x^{-1}(z_2)\bigr|'_x=\|v_0^1-v_0^2\|$.
    Similarly, $\bigl|\Phi_x^{-1}(q_1)-\Phi_x^{-1}(q_2)\bigr|_x^{\mathrm{e}}=\|u_0^1-u_0^2\|$ (see \eqref{eq:enorm} for the definition of $|\cdot|_x^{\mathrm{e}}$), and hence $(\sqrt{2})^{-1}\|u_0^1-u_0^2\|\leq\bigl|\Phi_x^{-1}(q_1)-\Phi_x^{-1}(q_2)\bigr|'_x\leq\|u_0^1-u_0^2\|$.
    Combining these estimates with \eqref{eq:hu} and setting $L:=\sqrt{2}\,L_0$ completes the proof.
\end{proof}

\subsection{Transverse distance in local center-unstable sets}\label{SEC:Transverse-Dist}

We now construct a transverse metric (cf.~\cite[\S3.4]{LY85}), which will play an important role in the proof of Proposition~\ref{Prop:Quotient-Coord}{\rm (2)}.
Choose $\delta_0\in(0,\delta_{cu}]$ sufficiently small so that Lemma~\ref{Lem:Geo-Graph} and Remark~\ref{Rem:CU-Back} apply and
\begin{equation}\label{eq:delta0-back}
	e^{-2\e}-2C\delta_0^\alpha\geq e^{-3\e},
\end{equation}
where $C>0$ is the constant in Lemma~\ref{Lem:Geo-Graph}{\rm (2)}.
Fix $\delta\in\bigl(0,\min\{\delta_0/50,\delta_u/4\}\bigr)$.
Recall that for every $x\in\Lambda$ and $y\in S_\delta^{cu}(x)$, $g_{x,y}$ is the graph map for $W_{x,2\delta}^u(y)$.
Define the intersection point
\begin{equation} \label{eq:zxy}
	z_x(y):=\Phi_x\bigl(0,\,\delta_0^{-1}\ell(x)g_{x,y}(0)\bigr)=\Psi_x(0,g_{x,y}(0))\in W_{x,2\delta}^u(y)\cap\Phi_x(\RR^c\oplus E^s(x))
\end{equation}
and define the transverse distance 
$$d'_x(x,y):=|\Phi_x^{-1}(z_x(y))|'_x.$$
\begin{Lemma}\label{Lem:Transverse-Growth}
	For $\delta_0$ and $\delta$ chosen as above, the following properties hold for every $x\in\Lambda$:
	\begin{enumerate}
		\item[(1)] For every $y\in S_\delta^{cu}(x)$, the point $z_x(y)$ belongs to $P_x^c$, satisfies the backward orbit condition in \eqref{eq:hol-conf}, and satisfies
		$$
		d'_x(x,y)\leq\frac{11}{10}\frac{\delta}{\delta_0}<\frac{1}{8}.
		$$
		\item[(2)] For every $y\in\cB$ with $f(y)\in S_\delta^{cu}(f(x))$ (and hence $y\in S_\delta^{cu}(x)$), we have
		$$
		d'_{f(x)}\bigl(f(x),f(y)\bigr)\leq e^{3\e}\,d'_x(x,y).
		$$
	\end{enumerate}
\end{Lemma}
\begin{proof}
	To prove Item~{\rm (1)}, note that since $z_x(y)\in W_{x,2\delta}^u(y)$, for every $k\geq0$, the point $f^{-k}(z_x(y))$ is well defined and belongs to $W_{f^{-k}x,2\delta}^u(f^{-k}y)$.
	Consequently,
	\begin{align*}
		\bigl|\Phi_{f^{-k}(x)}^{-1}(f^{-k}(z_x(y)))\bigr|_{f^{-k}(x)}^{\mathrm{e}}
		\leq\sqrt{2}\,\frac{\ell(f^{-k}x)}{\delta_0}\,\bigl\|f^{-k}(z_x(y))-f^{-k}(x)\bigr\|'_{f^{-k}x}\leq\frac{4\sqrt{2}\,\delta}{\delta_0}<\frac{1}{8}.
	\end{align*}
	Thus $z_x(y)$ satisfies \eqref{eq:hol-conf}, and Lemma~\ref{Lem:Geo-Graph}{\rm (4)} gives $z_x(y)\in P_x^{cu}\cap\Phi_x(\{v:v_u=0\})=P_x^c$.
	Moreover, since $|\Phi_x^{-1}(y)|'_x\leq\delta/\delta_0$ and $\lip(g_{x,y})\leq1/10$, we have
	\begin{equation}\label{eq:Tdis}
		\begin{aligned}
			d'_x(x,y)
			=|\Phi_x^{-1}(z_x(y))|'_x
			&=\frac{\ell(x)}{\delta_0}\,\bigl|g_{x,y}(0)\bigr|'_x\leq\frac{\ell(x)}{\delta_0}\Bigl(\bigl|g_{x,y}(y_0^u)\bigr|'_x+\bigl|g_{x,y}(0)-g_{x,y}(y_0^u)\bigr|'_x\Bigr)\\
			&\leq\frac{\ell(x)}{\delta_0}\Bigl(|y_0^{cs}|'_x+\frac{1}{10}\|y_0^u\|\Bigr)
			\leq\frac{11}{10}\frac{\delta}{\delta_0}<\frac{1}{8},
		\end{aligned}
	\end{equation}
	where $y_0=(y_0^u,y_0^{cs}):=\Psi_x^{-1}(y)$ satisfies $|y_0|'_x=\max\big\{|y_0^{cs}|'_x,~\|y_0^u\|\big\}\leq\delta\ell(x)^{-1}$ and $g_{x,y}(y_0^u)=y_0^{cs}$.
	
	\medskip
	
	We now prove Item~{\rm (2)}.
	Suppose that $f(y)\in S_\delta^{cu}(f(x))$.
	By Section~\ref{SEC:Aux-Part}, we have $y\in S_\delta^{cu}(x)$ and $f\bigl(W_{x,2\delta}^u(y)\bigr)\supset W_{f(x),2\delta}^u(f(y))$.
	By Item~{\rm (1)}, $z_x(y)\in P_x^c$ and $z_{f(x)}(f(y))\in P_{f(x)}^c$.
	Thus there exist unique $c,c'\in\RR^c$ such that
	$$
	z_x(y)=\sigma_x(0,c),
	\quad
	z_{f(x)}(f(y))=\sigma_{f(x)}(0,c').
	$$
	Since $h_x^{cu}(0)=0$ and $\|Dh_x^{cu}\|_\infty\leq1/10$, we have $\|h_x^{cu}(0,c)\|_x^s\leq\|c\|/10$. Thus,
	$$
	d'_x(x,y)=\bigl|\Phi_x^{-1}(z_x(y))\bigr|'_x=\max\bigl\{\|c\|,\,\|h_x^{cu}(0,c)\|_x^s\bigr\}=\|c\|.
	$$
	Similarly, $d'_{f(x)}(f(x),f(y))=\|c'\|$. By Item~(1), we have $\|c'\|<1/8<e^{-3\e}$ for $\varepsilon$ sufficiently small.
	
	Set $(u,c_{-1}):=G_x^{-1}(0,c')\in\RR^u\oplus\RR^c$.
	Since $\|(0,c')\|=\|c'\|<e^{-3\e}$, Remark~\ref{Rem:CU-Back} gives
	$$
	f^{-1}\bigl(z_{f(x)}(f(y))\bigr)=\sigma_x(u,c_{-1}).
	$$
	Since $z_{f(x)}(f(y))\in W_{f(x),2\delta}^u(f(y))\subset f\bigl(W_{x,2\delta}^u(y)\bigr)$, we have $\sigma_x(u,c_{-1})\in W_{x,2\delta}^u(y)$.
	Recall by definition that $\sigma_x(0,c)=z_x(y)\in\Psi_x(\graph(g_{x,y}))$.
	Since $\lip(g_{x,y})\leq1/10$, we obtain
	$$
	\delta_0\ell(x)^{-1}\|c_{-1}-c\|
	\leq\Bigl|g_{x,y}\bigl(\delta_0\ell(x)^{-1}u\bigr)-g_{x,y}(0)\Bigr|'_x
	\leq\frac{1}{10}\delta_0\ell(x)^{-1}\|u\|,
	$$
	and hence
	\begin{equation}\label{eq:c-lower}
		\|c\|\geq\|c_{-1}\|-\|c_{-1}-c\|\geq\|c_{-1}\|-\frac{1}{10}\|u\|.
	\end{equation}
	By Corollary~\ref{Cor:Charts}{\rm (1)--(2)}, we have $(A_x^{cu})^{-1}(0,c')=(0,\tilde{c})\in\{0\}\times\RR^c$ with $\|\tilde{c}\|\geq e^{-2\e}\|c'\|$.
	Since $G_x^{-1}(0)=0$ and $\|DG_x^{-1}-(A_x^{cu})^{-1}\|_\infty\leq C\delta_0^\alpha$ by Lemma~\ref{Lem:Geo-Graph}{\rm (2)}, we obtain
	$$
	\bigl\|(u,\,c_{-1}-\tilde{c})\bigr\|
	=\bigl\|G_x^{-1}(0,c')-(A_x^{cu})^{-1}(0,c')\bigr\|
	\leq C\delta_0^\alpha\|c'\|.
	$$
	In particular,
	$$
	\|u\|\leq C\delta_0^\alpha\|c'\|,
	\qquad
	\|c_{-1}-\tilde{c}\|\leq C\delta_0^\alpha\|c'\|.
	$$
	The second inequality gives $\|c_{-1}\|\geq\|\tilde{c}\|-\|c_{-1}-\tilde{c}\|\geq(e^{-2\e}-C\delta_0^\alpha)\|c'\|$.
	Combining these estimates with \eqref{eq:c-lower} and \eqref{eq:delta0-back}, we obtain
	$$
	d'_x(x,y)=\|c\|\geq\|c_{-1}\|-\frac{1}{10}\|u\|
	\geq\Bigl(e^{-2\e}-\frac{11}{10}C\delta_0^\alpha\Bigr)\|c'\|
	\geq e^{-3\e}\|c'\|
	=e^{-3\e}\,d'_{f(x)}\bigl(f(x),f(y)\bigr).
	$$
	Consequently, $d'_{f(x)}(f(x),f(y))\leq e^{3\e}\,d'_x(x,y)$, completing the proof of Item~{\rm (2)}.
\end{proof}

%----------------------------------------------------------------------
\subsection{Proof of Proposition~\ref{Prop:Quotient-Coord}}\label{SEC:Return-Coord}
%----------------------------------------------------------------------

\begin{proof}[Proof of Proposition~\ref{Prop:Quotient-Coord}]
	Recall from Section~\ref{SEC:SRB} that $x_0\in\supp(\mu|_{\Lambda_{\ell_0}})$ and that $S=S(x_0,r,\kappa)$ is the compact unstable stack over $\Lambda_{\ell_0}\cap B(x_0,r)$.
	Choose $\delta_0\in(0,\delta_{cu}]$ sufficiently small so that Lemma~\ref{Lem:Geo-Graph}, Remark~\ref{Rem:CU-Back}, and Lemma~\ref{Lem:Geo-Brown} (with $\Upsilon=1$) apply and \eqref{eq:delta0-back} holds.
	Note that \eqref{eq:delta0-back} implies $e^{2\e}+C\delta_0^\alpha\leq e^{3\e}$.
	Then fix
	$$
	\delta\in\Bigl(0,\,\min\Bigl\{\frac{\delta_0}{50},\,\frac{(2-\kappa)r}{2},\,\frac{\delta_u}{4}\Bigr\}\Bigr),
	$$
	so that \eqref{eq:L-D-cond} holds.
	Fix a sufficiently small radius $\rho\in(0,r)$, to be chosen below, and define
	$$
	\Sigma:=\Psi_{x_0}\bigl(\RR^c\oplus E^s(x_0)\bigr)=x_0+\bigl(E^c(x_0)\oplus E^s(x_0)\bigr),
	\quad
	B:=\Lambda_{\ell_0}\cap B(x_0,\rho)\subset\Lambda_{\ell_0}\cap B(x_0,r)\subset S.
	$$
	Since $y\mapsto W_{\loc}^u(y)$ is continuous on $\Lambda_{\ell_0}$ (see \cite[Lemmas~4.5--4.7]{LZ2024}), for $\rho$ sufficiently small, for every $y\in B$ the manifold $W_{\loc}^u(y)$ intersects $\Sigma$ transversely at a unique point
	$$
	q(y)\in W_{\loc}^u(y)\cap B(x_0,\kappa r)\cap\Sigma,
	$$
	which depends continuously on $y\in B$ and satisfies $|q(y)-y|\to0$ uniformly on $B$ as $\rho\to0$.
	Let $\pi_{x_0}^u,\pi_{x_0}^c,\pi_{x_0}^s$ be the projections associated with $E^u(x_0)\oplus E^c(x_0)\oplus E^s(x_0)$, and set $\pi_{x_0}^{cu}:=\pi_{x_0}^u+\pi_{x_0}^c$.
	Using the linear isometry $L_{x_0}^{cu}:\RR^u\oplus\RR^c\to E^u(x_0)\oplus E^c(x_0)$ from Section~\ref{SEC:Charts}, define the continuous map $\tau:B\to\RR^c$ by
	$$
	\tau(y):=(L_{x_0}^{cu})^{-1}\bigl(\pi_{x_0}^c(q(y)-x_0)\bigr).
	$$

	\medskip

	Recall the parametrization $\sigma_x(v)=\Phi_x(v,h_x^{cu}(v))$ defined in Remark~\ref{Rem:CU-Back}.
	Fix $x,y\in B$.
	Since $q(y)\in W_{\loc}^u(y)$ and $\ell(f^{-k}z)\leq\ell_0 e^{\e k}$ for every $z\in B\subset\Lambda_{\ell_0}$, the definition of $\Phi_x$, Theorem~\ref{Thm:Unstable}{\rm (3)}, and Lemma~\ref{Lem:Lyap-Norm}{\rm (3)} give, for every $k\geq0$,
	\begin{align*}
		\bigl|\Phi_{f^{-k}(x)}^{-1}(f^{-k}(q(y)))-\Phi_{f^{-k}(x)}^{-1}(f^{-k}(y))\bigr|'_{f^{-k}(x)}
		&=\frac{\ell(f^{-k}x)}{\delta_0}\,\bigl\|f^{-k}(q(y))-f^{-k}(y)\bigr\|'_{f^{-k}(x)}\\
		&\leq\frac{\ell(f^{-k}x)^2\,\ell(f^{-k}y)}{\delta_0}\,\bigl\|f^{-k}(q(y))-f^{-k}(y)\bigr\|'_{f^{-k}(y)}\\
		&\leq\frac{\ell_0^3\,e^{3\e k}}{\delta_0}\,\bigl(e^{\lambda_0-\e}-\delta_u^\alpha\bigr)^{-k}\,\|q(y)-y\|'_y\\
		&\leq\frac{\ell_0^4}{\delta_0}\,e^{-k(\lambda_0/4-3\e)}\,|q(y)-y|
		\leq\frac{\ell_0^4}{\delta_0}\,|q(y)-y|.
	\end{align*}
	By taking $\rho$ smaller if necessary, we may assume that $\delta_0^{-1}\ell_0^4|q(y)-y|<1/20$ for every $y\in B$.
	Then, for every $x\in B$, every $y\in B\cap S_\delta^{cu}(x)$, and every $k\geq0$, since
	$$
	|\Phi_{f^{-k}(x)}^{-1}(f^{-k}(y))|'_{f^{-k}(x)}\leq\delta/\delta_0<1/50,
	$$
	we obtain
	$$
	\bigl|\Phi_{f^{-k}(x)}^{-1}(f^{-k}(q(y)))\bigr|_{f^{-k}(x)}^{\mathrm{e}}\leq\sqrt{2}\Bigl(\frac{1}{50}+\frac{1}{20}\Bigr)<\frac{1}{8}.
	$$
	Thus $q(y)$ satisfies \eqref{eq:hol-conf}.
	By Lemma~\ref{Lem:Geo-Graph}{\rm (4)}, we also have $q(y)\in P_x^{cu}$, and hence $q(y)=\sigma_x(v)$ for a unique $v=(u,c)\in\RR^u\oplus\RR^c$ with $\|v\|\leq1/8$.

	\medskip
	To compare the $\RR^{cu}$-coordinates on $P_x^{cu}$ with the fixed coordinates given by $\tau$, for each $x\in B$, we define $\Theta_x:\RR^{cu}\to\RR^{cu}$ by
	$$
	\Theta_x(v):=(L_{x_0}^{cu})^{-1}\pi_{x_0}^{cu}\bigl(L_x^{cu}v+h_x^{cu}(v)\bigr),~~~~v\in \RR^{cu}.
	$$
	Equivalently, denoting by $\pi'_{cu}:\RR^{cu}\oplus E^s(x_0)\to\RR^{cu}$ the projection onto $\RR^{cu}$, we have
	$$
	\pi'_{cu}\bigl(\Phi_{x_0}^{-1}(\sigma_x(v))\bigr)
	=\frac{\ell(x_0)}{\ell(x)}\,\Theta_x(v)+\pi'_{cu}\bigl(\Phi_{x_0}^{-1}(x)\bigr),
	\qquad \forall v\in\RR^{cu}.
	$$
	Recall that $|w|\leq\|w\|_x^s$ and $\lip(h_x^{cu})\leq\|Dh_x^{cu}\|_\infty\leq1/10$.
	It follows that
	$$
	\lip(\Theta_x-\Id)
	\leq\bigl\|(L_{x_0}^{cu})^{-1}\pi_{x_0}^{cu}L_x^{cu}-\Id\bigr\|
	+\frac{1}{10}\bigl\|(L_{x_0}^{cu})^{-1}\pi_{x_0}^{cu}|_{E^s(x)}\bigr\|.
	$$
	Since $x\mapsto E^{cu}(x)\oplus E^s(x)$ and the map $x\mapsto L_x^{cu}$ are continuous on the compact Pesin set $\Lambda_{\ell_0}$, we have $\|(L_{x_0}^{cu})^{-1}\pi_{x_0}^{cu}L_x^{cu}-\Id\|\to 0$ and $\|\pi_{x_0}^{cu}|_{E^s(x)}\|\to 0$ uniformly for $x\in B$ as $\rho\to 0$.
	Hence, by taking $\rho$ smaller if necessary, we have $\lip(\Theta_x-\Id)\leq1/4$ for every $x\in B$.
	
	\smallskip
	
	Fix $x\in B$ and $y_1,y_2\in B\cap S_\delta^{cu}(x)$.
	Write $q_i:=q(y_i)=\sigma_x(v_i)$ with $v_i=(u_i,c_i)\in\RR^u\oplus\RR^c$ and $\|v_i\|\leq1/8$ for $i=1,2$.
	Since $q_1,q_2\in\Sigma=x_0+(E^c(x_0)\oplus E^s(x_0))$, we have $\pi_{x_0}^u(q_1-q_2)=0$.
	Thus, by the definitions of $\Phi_x$ and $\tau:B\to\RR^c$, we have
	$$
	\Theta_x(v_1)-\Theta_x(v_2)
	=\frac{\ell(x)}{\delta_0}(L_{x_0}^{cu})^{-1}\pi_{x_0}^{cu}(q_1-q_2)
	=\frac{\ell(x)}{\delta_0}\bigl(0,\,\tau(y_1)-\tau(y_2)\bigr).
	$$
	Together with $\lip(\Theta_x-\Id)\leq1/4$, this gives
	\begin{equation}\label{eq:tau-v-comp}
		\frac{3}{4}\|v_1-v_2\|
		\leq\frac{\ell(x)}{\delta_0}\,\|\tau(y_1)-\tau(y_2)\|
		\leq\frac{5}{4}\|v_1-v_2\|.
	\end{equation}
	Moreover, since the $\RR^u$-component of $\Theta_x(v_1)-\Theta_x(v_2)= \delta_0^{-1}\ell(x) \bigl(0,\,\tau(y_1)-\tau(y_2)\bigr)$ vanishes, we have
	\begin{align*}
		\|u_1-u_2\|
		&\leq\bigl \|\bigl(0,~\delta_0^{-1}\ell(x)\bigl(\tau(y_1)-\tau(y_2)\bigr)\bigr)-(u_1-u_2,~c_1-c_2)\bigr\|\\
		&=\bigl\|(\Theta_x-\Id)(v_1)-(\Theta_x-\Id)(v_2)\bigr\|\\
		&\leq\frac{1}{4}\|v_1-v_2\|
		\leq\frac{1}{4}\bigl(\|u_1-u_2\|+\|c_1-c_2\|\bigr).
	\end{align*}
	Therefore, we have
	\begin{equation}\label{eq:slope-two-pts}
		\|u_1-u_2\|\leq\frac{1}{3}\|c_1-c_2\|.
	\end{equation}
  
   \medskip
   
	Let $\cQ,\eta_2,\eta_1$ be as in Proposition~\ref{Prop:Quotient-Coord}.
	Restricting $\Lambda$ to an $f$-invariant subset of full $\mu$-measure if necessary, we may assume that $\eta_2(x)\subset S_\delta^{cu}(x)$ and Lemma~\ref{Lem:Local-Partition}{\rm (1)} holds for every $x\in\Lambda$.
	We now prove Item~{\rm (1)} of the proposition.	
	
	Fix $x\in B$ and let $y_1,y_2\in\eta_2(x)\subset B\cap S_\delta^{cu}(x)$.
	If $\eta_1(y_1)=\eta_1(y_2)$, then $y_1$ and $y_2$ lie in the same plaque of $S$, so $q(y_1)=q(y_2)$ and hence $\tau(y_1)=\tau(y_2)$.
	Conversely, suppose that $\tau(y_1)=\tau(y_2)$.
	
	By \eqref{eq:tau-v-comp}, we have $v_1=v_2$, and hence $q(y_1)=q(y_2)$.
	Since $q(y_i)\in W_{\loc}^u(y_i)$ for $i=1,2$, Lemma~\ref{Lem:Unstable-Char} gives
	$$
	\limsup_{k\to\infty}\frac{1}{k}\log|f^{-k}(y_1)-f^{-k}(y_2)|\leq-\lambda_0/4.
	$$
	Together with $\|f^{-k}(y_1)-f^{-k}(y_2)\|'_{f^{-k}x}\leq2\delta\ell(f^{-k}x)^{-1}$ for all $k\geq0$, this implies that $y_2\in W_{x,2\delta}^u(y_1)$.
	By Lemma~\ref{Lem:Local-Partition}{\rm (1)}, we obtain $y_2\in W_{x,2\delta}^u(y_1)\cap\eta_2(x)=\eta_1(y_1)$, and hence $\eta_1(y_1)=\eta_1(y_2)$.
	This proves Item~{\rm (1)}.

    \medskip
    
	Fix $x\in B$ and $y\in\eta_2(x)$.
	To apply \eqref{eq:tau-v-comp} and \eqref{eq:slope-two-pts}, set $y_1:=y$ and $y_2:=x$, and write $q_i:=q(y_i)=\sigma_x(v_i)$ with $v_i=(u_i,c_i)$ and $\|v_i\|\leq1/8$ for $i=1,2$.
	Define the affine map $\psi:\RR^c\to\RR^u$ by
	$$
	\psi(c):=u_1+\frac{\langle c-c_1,\,c_2-c_1\rangle}{\|c_2-c_1\|^2}\,(u_2-u_1)
	~~\text{if }c_1\neq c_2,
	~~\text{and}~~
	\psi(c)\equiv u_1~~\text{if }c_1=c_2,
	$$
	where $\langle\cdot,\cdot\rangle$ and $\|\cdot\|$ denote the standard Euclidean inner product and the corresponding norm on $\RR^c$, respectively.
	By the definition of $\psi$ and \eqref{eq:slope-two-pts}, we have $\psi(c_i)=u_i$ for $i=1,2$, $\sup_{c\in\RR^c}\|D_c\psi\|\leq1/3$, $\Hol_\alpha(D\psi)=0$, and
	$$
	\|\psi(0)\|\leq\|u_1\|+\frac{1}{3}\|c_1\|\leq\frac{1}{8}+\frac{1}{24}=\frac{1}{6}<\frac{1}{4}.
	$$
	Hence $\psi$ is $1$-admissible.
	Set $K:=\{\sigma_x(\psi(c),c):\|c\|<1/3\}\subset P_x^{cu}$.
	Since $\|c_i\|\leq\|v_i\|\leq1/8<1/3$ for $i=1,2$, we have $q_1,q_2\in K$.
	Put $z_1:=z_x(y)$ and $z_2:=z_x(x)=x$.
	By Lemma~\ref{Lem:Transverse-Growth}{\rm (1)}, we have $z_1,z_2\in P_x^c$, and the four points $z_1,z_2,q_1,q_2$ satisfy \eqref{eq:hol-conf}.
	They also satisfy \eqref{eq:hol-exp}, since for $i=1,2$, both $z_i$ and $q_i$ approach $y_i$ along backward orbits at an exponential rate of at most $-\lambda_0/4$.
	
	Applying Lemma~\ref{Lem:Geo-Brown} with $L:=L(1)$ (independent of $x$, $y$, and $\psi$) and noting that $\Phi_x^{-1}(z_2)=0$ and $|\Phi_x^{-1}(z_1)|'_x=d'_x(x,y)$, we obtain
	$$
	L^{-1}d'_x(x,y)\leq\bigl|\Phi_x^{-1}(q_1)-\Phi_x^{-1}(q_2)\bigr|'_x\leq L\,d'_x(x,y).
	$$
	Since $\lip(h_x^{cu})\leq1/10$, we also have $(\sqrt{2})^{-1}\|v_1-v_2\|\leq|\Phi_x^{-1}(q_1)-\Phi_x^{-1}(q_2)|'_x\leq\|v_1-v_2\|$.
	Combining these estimates with \eqref{eq:tau-v-comp} and the bounds $1\leq\ell(x)\leq\ell_0$ on $B\subset\Lambda_{\ell_0}$, we obtain a constant $N=N(\delta_0,\ell_0,L)\geq1$ such that
	\begin{equation}\label{eq:geo-endpoints}
		N^{-1}d'_x(x,y)\leq\|\tau(y)-\tau(x)\|\leq N\,d'_x(x,y),
		\quad \forall x\in B,\ y\in\eta_2(x).
	\end{equation}
	We now complete the proof of Item~{\rm (2)} of the proposition.
	Fix $x\in B$ and an integer $m\geq1$ such that $f^m(x)\in B$.
	Let $y\in(f^{-m}\eta_2)(x)$.
	Since $f^m(y)\in\eta_2(f^m(x))$ and $\eta_2$ is $f$-decreasing, we have $f^j(y)\in\eta_2(f^j(x))\subset S_\delta^{cu}(f^j(x))$ for all $0\leq j\leq m$.
	Successive applications of Lemma~\ref{Lem:Transverse-Growth}{\rm (2)} give
	$$
	d'_{f^m(x)}\bigl(f^m(x),f^m(y)\bigr)\leq e^{3\e m}\,d'_x(x,y).
	$$
	Since $x,f^m(x)\in B$, $y\in\eta_2(x)$, and $f^m(y)\in\eta_2(f^m(x))$, applying \eqref{eq:geo-endpoints} at $x$ and $f^m(x)$ yields
	$$
	\|\tau(f^m(y))-\tau(f^m(x))\|
	\leq N\,d'_{f^m(x)}\bigl(f^m(x),f^m(y)\bigr)
	\leq N e^{3\e m}\,d'_x(x,y)
	\leq N^2 e^{3\e m}\,\|\tau(y)-\tau(x)\|.
	$$
	This proves Item~{\rm (2)} and completes the proof of Proposition~\ref{Prop:Quotient-Coord}.
\end{proof}

%======================================================================
\section{Entropy along unstable manifolds}\label{SEC:Entropy}
%======================================================================

The main goal of this section is to prove that for every $f$-decreasing measurable partition $\eta$ subordinate to $W^u$, we have $h_\mu(f,\eta)=h_\mu(f)$.
Since this section deals with the entropy of measurable partitions that need not be countable, we refer the reader to \cite{Rokhlin67} for the necessary background.

As in \cite{LY85}, throughout this paper, $h_\mu(f,\eta)$ denotes the entropy of $f^{-1}$ with respect to the partition $\eta$ in the sense of \cite[\S7.1]{Rokhlin67}.
In Rokhlin's notation, the entropies of $f$ and $f^{-1}$ with respect to $\eta$ coincide whenever $H_\mu(\eta)<\infty$, but may differ in general.
Nevertheless, we always have $h_\mu(f)=h_\mu(f^{-1})$.
By applying the results of \cite[\S7.1, \S9.1, and \S9.3]{Rokhlin67} to the automorphism $f^{-1}$, we have
$$
h_\mu(f,\alpha):=H_\mu\Bigl(\alpha\mid\bigvee_{k\geq1}f^k\alpha\Bigr)\leq h_\mu(f)
$$
for every measurable partition $\alpha$.
In particular, if $\alpha$ is $f$-decreasing, then $h_\mu(f,\alpha)=H_\mu(\alpha\mid f\alpha)$.

\begin{Theorem}\label{Thm:Entropy-Capture}
	Assume that \textup{(H1)--(H4)} hold and that $\mu$ is an ergodic $f$-invariant probability measure with $\lambda_1>0$.
	Then, for every $f$-decreasing measurable partition $\eta$ subordinate to $W^u$, we have $h_\mu(f,\eta)=h_\mu(f)$.
\end{Theorem}

We first show that any two $f$-decreasing measurable partitions subordinate to $W^u$ have the same entropy.
\begin{Lemma}\label{Lem:Subord-Entropy-Indep}
	Assume that \textup{(H1)--(H4)} hold and that $\mu$ is an ergodic $f$-invariant probability measure with $\lambda_1>0$.
	Then, for any two $f$-decreasing measurable partitions $\eta$ and $\eta'$ subordinate to $W^u$, we have $h_\mu(f,\eta)=h_\mu(f,\eta')$.
\end{Lemma}
\begin{proof}
	Note that Item~{\rm (3)} of Definition~\ref{Def:Subordinate} implies that $\bigvee_{n\geq0}f^{-n}\eta$ is the partition into points modulo $\mu$.
	By Lemma~\ref{Coro:finite-entropy}, we have $h_\mu(f)<\infty$, and hence $h_\mu(f,\eta)$, $h_\mu(f,\eta')$, and $h_\mu(f,\eta\vee\eta')$ are all finite.
	It suffices to show that $h_\mu(f,\eta\vee\eta')=h_\mu(f,\eta)$, as the claim then follows by symmetry.
	For any two $f$-decreasing measurable partitions $\alpha,\beta$, the $f$-invariance of $\mu$ gives
	\begin{align*}
		h_\mu(f,\alpha\vee\beta)
		&= H_\mu(\alpha\vee\beta\mid f\alpha\vee f\beta)
		= H_\mu(\alpha\mid f\alpha\vee f\beta)+H_\mu(\beta\mid \alpha\vee f\alpha\vee f\beta)\\
		&= H_\mu(\alpha\mid f\alpha\vee f\beta)+H_\mu(\beta\mid \alpha\vee f\beta)= H_\mu(\alpha\mid f\alpha\vee f\beta)+H_\mu(f\beta\mid f\alpha\vee f^2\beta)\\
		&= H_\mu(\alpha\mid f\alpha\vee f\beta\vee f^2\beta)+H_\mu(f\beta\mid f\alpha\vee f^2\beta)= H_\mu(\alpha\vee f\beta\mid f\alpha\vee f^2\beta) \\
		&= h_\mu(f,\alpha\vee f\beta).
	\end{align*}
    Applying this identity repeatedly with $\alpha=\eta$ and $\beta=\eta'$ yields, for every $n\geq1$,
	\begin{align*}
		h_\mu(f,\eta\vee\eta')
		&= h_\mu(f,\eta\vee f^n\eta')
		= H_\mu(\eta\vee f^n\eta'\mid f\eta\vee f^{n+1}\eta') \\
		&= H_\mu(\eta\mid f\eta\vee f^{n+1}\eta') + H_\mu(f^n\eta'\mid \eta\vee f^{n+1}\eta') \\
		&= H_\mu(\eta\mid f\eta\vee f^{n+1}\eta') + H_\mu(\eta'\mid f^{-n}\eta\vee f\eta').
	\end{align*}
	Recall that $\bigvee_{n\geq0}f^{-n}\eta$ is the partition into points modulo $\mu$.
	Since $H_\mu(\eta'\mid f\eta')=h_\mu(f,\eta')<\infty$ and $f^{-n}\eta$ increases to the partition into points modulo $\mu$, we obtain
	$$
	\lim_{n\to\infty} H_\mu(\eta'\mid f^{-n}\eta\vee f\eta')=0.
	$$
	It remains to show that $H_\mu(\eta\mid f\eta\vee f^{n+1}\eta')\to H_\mu(\eta\mid f\eta)=h_\mu(f,\eta)$ as $n\to\infty$.
	Note that for every $n\geq0$, we have $H_\mu(\eta\mid f\eta\vee f^{n+1}\eta')\leq H_\mu(\eta\mid f\eta)$.
	To obtain the reverse inequality in the limit, consider
	$$
	D_n:=\bigl\{x\in\Lambda:(f\eta)(x)\subset(f^{n+1}\eta')(x)\bigr\}.
	$$
	We claim that $\mu(D_n)\to1$ as $n\to\infty$.
	By the $f$-invariance of $\mu$, we have
	$$
	\mu(D_n)=\mu\bigl(\{z\in\Lambda:f^{-n}(\eta(z))\subset\eta'(f^{-n}z)\}\bigr).
	$$
	On the one hand, by Definition~\ref{Def:Subordinate}{\rm (2)}, for $\mu$-almost every $y\in\Lambda$ there exists $\delta(y)\in(0,\delta_u]$ such that $W_{\delta(y)}^u(y)\subset\eta'(y)$.
	Given any $\gamma>0$, choose $\delta_\gamma>0$ such that $\mu(\{y\in\Lambda:\delta(y)<\delta_\gamma\})<\gamma$.
	
	On the other hand, by Definition~\ref{Def:Subordinate}{\rm (3)}, for $\mu$-almost every $z\in\Lambda$ there exists an integer $N(z)\geq0$ such that $\eta(z)\subset f^{N(z)}(W_{\loc}^u(f^{-N(z)}z))$.
	By backward contraction along local unstable manifolds, there exists an integer $n(z)\geq N(z)$ such that for every $n\geq n(z)$ and every $w\in f^{-n}(\eta(z))$, we have
	$$
	w\in f^{-(n-N(z))}W_{\loc}^u(f^{-N(z)}z)\subset W_{\delta_\gamma}^u(f^{-n}z).
	$$
	By the $f$-invariance of $\mu$, for every $n\geq1$, we have
	$$
	\mu(\{z\in\Lambda:\delta(f^{-n}z)<\delta_\gamma\})<\gamma.
	$$
	Thus, whenever $n\geq n(z)$ and $\delta(f^{-n}z)\geq\delta_\gamma$, we have
	$$
	f^{-n}(\eta(z))\subset W_{\delta_\gamma}^u(f^{-n}z)
	\subset W_{\delta(f^{-n}z)}^u(f^{-n}z)\subset\eta'(f^{-n}z).
	$$
	Since $\mu(\{z\in\Lambda:n(z)>n\})\to0$ as $n\to\infty$, it follows that
	$$
	\liminf_{n\to\infty}\mu(D_n)\geq1-\gamma.
	$$
	Since $\gamma>0$ is arbitrary, we conclude that $\mu(D_n)\to1$.

	Note that $(f\eta\vee f^{n+1}\eta')(x)=(f\eta)(x)$ for every $x\in D_n$.
	Consequently, we have
	$$
	H_\mu(\eta\mid f\eta\vee f^{n+1}\eta')
	=\int_{\cA}-\log\mu_{(f\eta\vee f^{n+1}\eta')(x)}(\eta(x))\,{\rm d}\mu(x)
	\geq \int_{D_n}-\log\mu_{(f\eta)(x)}(\eta(x))\,{\rm d}\mu(x).
	$$
	Since $-\log\mu_{(f\eta)(x)}(\eta(x))$ is nonnegative and integrable (with integral $h_\mu(f,\eta)<\infty$) and $\mu(D_n)\to1$, it follows that
	$$
	\liminf_{n\to\infty}H_\mu(\eta\mid f\eta\vee f^{n+1}\eta')
	\geq \int_{\cA}-\log\mu_{(f\eta)(x)}(\eta(x))\,{\rm d}\mu(x)
	=h_\mu(f,\eta).
	$$
	Therefore, $h_\mu(f,\eta\vee\eta')=h_\mu(f,\eta)$.
	By symmetry, we also have $h_\mu(f,\eta\vee\eta')=h_\mu(f,\eta')$, completing the proof.
\end{proof}

\subsection{Transverse entropy between $\eta_1$ and $\eta_2$}\label{SEC:Decreasing-Entropy}
Throughout this subsection, we assume that \textup{(H1)--(H4)} hold and that $\mu$ is an ergodic $f$-invariant probability measure with $\lambda_1>0$.
Recall the two partitions $\eta_1$ and $\eta_2$ constructed at the end of Section~\ref{SEC:Partitions}.
The following lemma describes the relation between their entropies.

\begin{Lemma}\label{Lem:Enlargement}
	Suppose that $\eta$ is an $f$-decreasing measurable partition such that $\bigvee_{n\geq0}f^{-n}\eta$ is the partition into points modulo $\mu$.
	For any countable measurable partition $\cQ$ with $H_\mu(\cQ)<\infty$, set $\eta_2:=\cQ^+$ and $\eta_1:=\eta\vee\eta_2$.
	Then both $\eta_1$ and $\eta_2$ are $f$-decreasing, and
	$$
	h_\mu(f,\eta_2)=h_\mu(f,\cQ),
	\quad
	h_\mu(f,\eta_1)=h_\mu(f,\eta).
	$$
\end{Lemma}
\begin{proof}
	Since $f\eta_2=\bigvee_{k\geq1}f^k\cQ\leq\eta_2$ and $f\eta\leq\eta$, we have $f\eta_1=f\eta\vee f\eta_2\leq\eta\vee\eta_2=\eta_1$.
	Thus both $\eta_1$ and $\eta_2$ are $f$-decreasing.
	Moreover, using $\eta_2=\cQ\vee f\eta_2$ and $H_\mu(\cQ)<\infty$, we obtain
	$$
	h_\mu(f,\eta_2)
	= H_\mu(\eta_2\mid f\eta_2)
	= H_\mu(\cQ\vee f\eta_2\mid f\eta_2)
	= H_\mu\Bigl(\cQ\,\Big|\,\bigvee_{k\geq1}f^k\cQ\Bigr)
	= h_\mu(f,\cQ).
	$$
	To prove the second identity, note that $(\eta\vee\cQ)^+=\eta^+\vee\cQ^+=\eta\vee\eta_2=\eta_1$, and hence 
	$$h_\mu(f,\eta_1)=h_\mu(f,\eta\vee\cQ).$$
	Since $\eta$ is $f$-decreasing, we have
	$$
	H_\mu(\eta\vee\cQ\mid f\eta)
	= H_\mu(\eta\mid f\eta)+H_\mu(\cQ\mid\eta)
	\leq h_\mu(f,\eta)+H_\mu(\cQ)<\infty.
	$$
	Therefore, we obtain
\begin{align*}
	h_\mu(f,\eta_1)-h_\mu(f,\eta)
	&= h_\mu(f,\eta\vee\cQ)-h_\mu(f,\eta)= H_\mu(\eta\vee\cQ\mid f\eta_2\vee f\eta)-H_\mu(\eta\mid f\eta)\\
 (\text{by}~H_\mu(\eta\vee\cQ\mid f\eta)<\infty)~~&= \lim_{m\to\infty} H_\mu\biggl(\eta\vee\cQ\,\Big|\,f\eta\vee\bigvee_{j=1}^{m}f^{j}\cQ\biggr)-H_\mu(\eta\mid f\eta)\\
%	&= \lim_{m\to\infty}H_\mu\biggl(\eta\vee\bigvee_{j=0}^{m}f^{j}\cQ\,\Big|\,f\eta\biggr)-H_\mu\biggl(\bigvee_{j=1}^{m}f^{j}\cQ\,\Big|\,f\eta\biggr)-H_\mu(\eta\mid f\eta)\\
%	&= \lim_{m\to\infty}\Biggl(H_\mu\biggl(\bigvee_{j=0}^{m}f^{j}\cQ\,\Big|\,\eta\biggr)-H_\mu\biggl(\bigvee_{j=0}^{m-1}f^{j}\cQ\,\Big|\,\eta\biggr)\Biggr)\\
	&= \lim_{m\to\infty}H_\mu\biggl(f^{m}\cQ\,\Big|\,\eta\vee\bigvee_{j=0}^{m-1}f^{j}\cQ\biggr)= \lim_{m\to\infty}H_\mu\biggl(\cQ\,\Big|\,f^{-m}\eta\vee\bigvee_{j=1}^{m}f^{-j}\cQ\biggr)\\
(\text{by}~H_\mu(\cQ)<\infty)~~&= H_\mu\biggl(\cQ\,\Big|\,\bigvee_{n\geq 0}f^{-n}\eta\vee\bigvee_{j\geq 1}f^{-j}\cQ\biggr)
	= 0,
\end{align*}
	where the last equality holds because $\bigvee_{n\geq0}f^{-n}\eta$ is the partition into points modulo $\mu$.
\end{proof}

\begin{Proposition}\label{Prop:Transverse-Entropy}
	Assume that $d_c\geq1$.
    Let $B\subset\Lambda_{\ell_0}\cap B(x_0,r)$ be the compact set given by Proposition~\ref{Prop:Quotient-Coord}, together with $\delta>0$, $\tau:B\to\RR^{d_c}$, and $N\geq1$.
	Let $\cQ$ be any countable Borel partition of $\cA$ with $H_\mu(\cQ)<\infty$ that is adapted to $(\{\Psi_x\},\delta)$ and refines both $\{S\cap\cA,\cA\setminus S\}$ and $\{B,\cA\setminus B\}$.
	Set $\eta_2:=\cQ^+$ and $\eta_1:=\eta\vee\eta_2$.
	Then
	$$
	h_\mu(f,\eta_2)-h_\mu(f,\eta_1)\leq3\e d_c.
	$$
\end{Proposition}
\begin{proof}
	Set $h_1:=h_\mu(f,\eta_1)$ and $h_2:=h_\mu(f,\eta_2)$.
	Let $\mu_B(\cdot):=\mu(B\cap\cdot)/\mu(B)$ be the normalized restriction of $\mu$ to $B$.
	Define the first return time to $B$ by
	$$
	m_1(x):=\inf\{n\geq1:f^n(x)\in B\},
	$$
	which is finite for $\mu_B$-almost every $x\in B$.
	Let $T:B\to B$ be the first return map on $B$ given by $T(x):=f^{m_1(x)}(x)$, which preserves $\mu_B$.
	For each integer $k\geq1$, define the $k$-th positive return time to $B$ by
	$$
	m_k(x):=\sum_{i=0}^{k-1}m_1(T^i(x)).
	$$
	Thus $0<m_1(x)<m_2(x)<\cdots$ are precisely the positive integers $n$ for which $f^n(x)\in B$, and $T^k(x)=f^{m_k(x)}(x)$.
	By Kac's lemma, $\int_B m_1\,{\rm d}\mu_B=1/\mu(B)$, which, together with the $T$-invariance of $\mu_B$, gives $\int_B m_k\,{\rm d}\mu_B=k/\mu(B)$.
    
    Since $\cQ$ refines $\{B,\cA\setminus B\}$, we have $\eta_1(x)\subset\eta_2(x)\subset B$ for every $x\in B$.
    Thus the restrictions of $\eta_1$ and $\eta_2$ to $B$ are measurable partitions of $(B,\mu_B)$, still denoted by $\eta_1$ and $\eta_2$, respectively.
    Moreover, $(\mu_B)_{\eta_i(x)}=\mu_{\eta_i(x)}$ for $\mu_B$-almost every $x\in B$ and $i=1,2$.

	\medskip
	We claim that for every integer $k\geq1$:
	\begin{enumerate}
		\item[(a)] for $\mu_B$-almost every $x\in B$,
		\begin{equation}\label{eq:induced-atoms}
			(T^{-k}\eta_2)(x)=(f^{-m_k(x)}\eta_2)(x)
			\quad\text{and}\quad
			(T^{-k}\eta_1)(x)=\eta_1(x)\cap(T^{-k}\eta_2)(x);
		\end{equation}
		\item[(b)] the conditional entropies of $T^{-k}\eta_2$ on $(B,\mu_B)$ satisfy
		\begin{equation}\label{eq:induced-entropy}
			H_{\mu_B}(T^{-k}\eta_2\mid\eta_2)=\frac{k\cdot h_2}{\mu(B)}
			\quad\text{and}\quad
			H_{\mu_B}(T^{-k}\eta_2\mid\eta_1)=\frac{k\cdot h_1}{\mu(B)}.
		\end{equation}
	\end{enumerate}

	To prove {\rm (a)}, let $y\in(f^{-m_k(x)}\eta_2)(x)$, so that $f^{m_k(x)}(y)\in\eta_2(f^{m_k(x)}(x))$.
	Since $\eta_2=\cQ^+$ and $\cQ$ refines $\{B,\cA\setminus B\}$, we have $f^j(y)\in B$ if and only if $f^j(x)\in B$ for every $0\leq j\leq m_k(x)$.
	In particular, 
	$$y\in B,~~m_k(y)=m_k(x),~~\text{and}~~ T^k(y)\in\eta_2(T^k(x)),~~~~~\Longrightarrow~~ (f^{-m_k(x)}\eta_2)(x)\subset (T^{-k}\eta_2)(x).$$
	Conversely, if $y\in(T^{-k}\eta_2)(x)$, then $y\in B$ and $f^{m_k(y)}(y)\in\eta_2(f^{m_k(x)}(x))$.
	Again, since $\eta_2=\cQ^+$ and $\cQ$ refines $\{B,\cA\setminus B\}$, we have
	$$
	f^{m_k(y)-j}(y)\in B
	\quad\Longleftrightarrow\quad
	f^{m_k(x)-j}(x)\in B
	$$
	for every $j\geq0$.
	Since $x,y\in B$ and $m_k(x)$ and $m_k(y)$ are their respective $k$-th return times to $B$, it follows that $m_k(x)=m_k(y)$.
	Hence, $y\in(f^{-m_k(x)}\eta_2)(x)$ and so $(f^{-m_k(x)}\eta_2)(x)=(T^{-k}\eta_2)(x)$.

	To prove the second equality in \eqref{eq:induced-atoms}, note that iterating Lemma~\ref{Lem:Local-Partition}{\rm (2)} gives
	$$(f^{-m}\eta_1)(x)=\eta_1(x)\cap(f^{-m}\eta_2)(x)$$ 
	for every $m\geq1$.
	Since $\eta_1$ refines $\eta_2$, by the same argument as above, we have $m_k(x)=m_k(y)$ for every $y\in(f^{-m_k(x)}\eta_1)(x)\subset(f^{-m_k(x)}\eta_2)(x)$, and hence $(T^{-k}\eta_1)(x)=(f^{-m_k(x)}\eta_1)(x)$.
	Therefore,
	$$
	(T^{-k}\eta_1)(x)=(f^{-m_k(x)}\eta_1)(x)=\eta_1(x)\cap(T^{-k}\eta_2)(x).
	$$
    This completes the proof of (a).
    
	To prove {\rm (b)}, for each $i\in\{1,2\}$, set $I_i(z):=-\log\mu_{\eta_i(z)}\big((f^{-1}\eta_i)(z)\big)$, so that $\int_{\cA}I_i\,{\rm d}\mu=H_\mu(f^{-1}\eta_i\mid\eta_i)$.
	Since $\eta_i\leq f^{-1}\eta_i$, the uniqueness of conditional measures and the $f$-invariance of $\mu$ give, for every $m\geq1$ and $\mu$-almost every $z\in\cA$,
	\begin{align*}
		\mu_{\eta_i(z)}\bigl((f^{-(m+1)}\eta_i)(z)\bigr)
		&= \mu_{\eta_i(z)}\bigl((f^{-1}\eta_i)(z)\bigr)\cdot\mu_{(f^{-1}\eta_i)(z)}\bigl((f^{-(m+1)}\eta_i)(z)\bigr)\\
		&= \mu_{\eta_i(z)}\bigl((f^{-1}\eta_i)(z)\bigr)\cdot\mu_{\eta_i(fz)}\bigl((f^{-m}\eta_i)(fz)\bigr).
	\end{align*}
	Therefore, for every $m\geq1$ and $\mu$-almost every $z\in\cA$,
	$$
	-\log\mu_{\eta_i(z)}\bigl((f^{-m}\eta_i)(z)\bigr)=\sum_{j=0}^{m-1}I_i(f^j z).
	$$
	Combining \eqref{eq:induced-atoms} with the preceding identity and applying Kac's lemma, we obtain
	$$
	H_{\mu_B}(T^{-k}\eta_2\mid\eta_2)
	=\frac{1}{\mu(B)}\int_B\sum_{j=0}^{m_k(x)-1}I_2(f^j x)\,{\rm d}\mu(x)
	=\frac{k}{\mu(B)}\int_{\cA}I_2\,{\rm d}\mu
	=\frac{k}{\mu(B)}\,h_2.
	$$
	Moreover, by \eqref{eq:induced-atoms}, we have $H_{\mu_B}(T^{-k}\eta_1\mid\eta_1)=H_{\mu_B}(\eta_1 \vee T^{-k}\eta_2\mid\eta_1)=H_{\mu_B}(T^{-k}\eta_2\mid\eta_1)$.
	The same calculation with $I_1$ in place of $I_2$ yields $H_{\mu_B}(T^{-k}\eta_2\mid\eta_1)=H_{\mu_B}(T^{-k}\eta_1\mid\eta_1)=kh_1/\mu(B)$.
	This proves \eqref{eq:induced-entropy}.
	
    By \eqref{eq:induced-entropy}, we have
    $$\frac{k}{\mu(B)}(h_2-h_1)=H_{\mu_B}(T^{-k}\eta_2\mid\eta_2)-H_{\mu_B}(T^{-k}\eta_2\mid\eta_1).$$
    Let $\cG_j$ be the countable partition of $\RR^{d_c}$ into half-open dyadic cubes $\prod_{i=1}^{d_c}[n_i2^{-j},(n_i+1)2^{-j})$, where $n_i\in\ZZ$.
    Pulling back $\cG_j$ by $\tau$, we obtain a partition $\cP_j:=\big\{\tau^{-1}(G):G\in\cG_j,\ \tau^{-1}(G)\neq\emptyset\big\}$ of $B$.
    Since $\tau$ is continuous by Proposition~\ref{Prop:Quotient-Coord} and $B$ is compact, $\tau(B)$ is bounded, and hence $\cP_j$ is a finite partition.
    By construction, $\cG_j\leq\cG_{j+1}$, and hence $\cP_j\leq\cP_{j+1}$ for every $j\geq1$.
    We now show that
    \begin{itemize}
    	\item $\eta_2\vee\cP_j\nearrow\eta_1$ modulo $\mu_B$ as $j\to\infty$.
    \end{itemize}
    Indeed, since $\diam(\cG_j)\to0$, two points $x,y\in B$ belong to the same atom of $\cP_j$ for every $j\geq1$ if and only if $\tau(x)=\tau(y)$.
    By Proposition~\ref{Prop:Quotient-Coord}{\rm (1)}, for $\mu_B$-almost every $x\in B$, the atom of $\bigvee_{j\geq1}(\eta_2\vee\cP_j)$ containing $x$ is given by
    $$
    \eta_2(x)\cap\bigcap_{j\geq1}\cP_j(x)
    =\bigl\{y\in\eta_2(x):\tau(y)=\tau(x)\bigr\}
    =\eta_1(x).
    $$
    Since $\eta_2\vee\cP_j\nearrow\eta_1$ modulo $\mu_B$ and $H_{\mu_B}(T^{-k}\eta_2\mid\eta_2\vee\cP_1)\leq H_{\mu_B}(T^{-k}\eta_2\mid\eta_2)=kh_2/\mu(B)<\infty$, we obtain
    \begin{equation}\label{eq:eofPj}
    	\lim_{j\to\infty}H_{\mu_B}(T^{-k}\eta_2\mid\eta_2\vee\cP_j)=H_{\mu_B}(T^{-k}\eta_2\mid\eta_1).
    \end{equation}
    For each $j\geq1$, we have $H_{\mu_B}(\cP_j\mid\eta_2)\leq\log(\#\cP_j)<\infty$.
    Since $T^k$ preserves $\mu_B$, we also have $H_{\mu_B}(T^{-k}\cP_j\mid T^{-k}\eta_2)=H_{\mu_B}(\cP_j\mid\eta_2)<\infty$.
    By the fact that $\eta_2\leq T^{-k}\eta_2$, we obtain
    \begin{align*}
   	 ~&H_{\mu_B}(T^{-k}\eta_2\mid\eta_2)+H_{\mu_B}(T^{-k}\cP_j\mid T^{-k}\eta_2)\\
   	=~&H_{\mu_B}(T^{-k}\eta_2\vee T^{-k}\cP_j\mid\eta_2) \leq H_{\mu_B}(\cP_j\vee T^{-k}\eta_2\vee T^{-k}\cP_j\mid\eta_2)\\
   	=~&H_{\mu_B}(\cP_j\mid\eta_2)+H_{\mu_B}(T^{-k}\eta_2\mid\eta_2\vee\cP_j)+H_{\mu_B}(T^{-k}\cP_j\mid T^{-k}\eta_2\vee\cP_j).
    \end{align*}
	It follows that
	\begin{equation}\label{eq:grid-chain}
		H_{\mu_B}(T^{-k}\eta_2\mid\eta_2)-H_{\mu_B}(T^{-k}\eta_2\mid\eta_2\vee\cP_j)
		\leq H_{\mu_B}(T^{-k}\cP_j\mid T^{-k}\eta_2\vee\cP_j).
	\end{equation}

	It remains to estimate the right-hand side of \eqref{eq:grid-chain} and then let $j\to\infty$.
    Fix a subset $\Omega_0\subset B$ with $\mu_B(\Omega_0)=1$ on which Proposition~\ref{Prop:Quotient-Coord}{\rm (1)--(2)} and \eqref{eq:induced-atoms} hold.
    For every $x\in\Omega_0$ and every $y\in(T^{-k}\eta_2)(x)\cap\cP_j(x)$, we have $y\in(f^{-m_k(x)}\eta_2)(x)$ and $\|\tau(y)-\tau(x)\|\leq\sqrt{d_c}\,2^{-j}$.
	Then, by Proposition~\ref{Prop:Quotient-Coord}{\rm (2)}, we obtain
	$$
	\|\tau(T^k(y))-\tau(T^k(x))\|\leq\sqrt{d_c}\,N^2e^{3\e m_k(x)}\,2^{-j}.
	$$
	Thus, the diameter with respect to the Euclidean distance in $\RR^{d_c}$ satisfies 
	$$\diam \left(\tau\Big(T^k \big( (T^{-k}\eta_2)(x)\cap\cP_j(x) \big)\Big) \right)\leq 2\cdot 2^{-j}\, \sqrt{d_c} \, N^2 e^{3\e m_k(x)}.$$
	Therefore, by the construction of $\cG_j$ we have
	\begin{align*}
		\#\left\{G_j\in \cG_j:G_j \cap \tau\Big(T^k \big( (T^{-k}\eta_2)(x)\cap\cP_j(x) \big)\Big) \neq \emptyset \right\}  \leq  &\bigl(\lceil 2 \sqrt{d_c} \, N^2 e^{3\e m_k(x)}\rceil+1\bigr)^{d_c}\\
		\leq &\big(4\sqrt{d_c}\,N^2\big)^{d_c}\,e^{3\e d_c m_k(x)}.
	\end{align*}
	Integrating the logarithm of this bound over $(B,\mu_B)$ and applying Kac's lemma, we obtain
	\begin{align*}
		H_{\mu_B}(T^{-k}\cP_j\mid T^{-k}\eta_2\vee\cP_j)
		&\leq\int_B\Bigl(d_c\log(4\sqrt{d_c}\,N^2)+3\e d_c m_k(x)\Bigr){\rm d}\mu_B(x)\\
		&=d_c\log(4\sqrt{d_c}\,N^2)+3\e d_c\,\frac{k}{\mu(B)}.
	\end{align*}
	Letting $j\to\infty$ in \eqref{eq:grid-chain} and using \eqref{eq:eofPj} and \eqref{eq:induced-entropy}, we obtain
	$$
	\frac{k}{\mu(B)}(h_2-h_1)
	\leq d_c\log(4\sqrt{d_c}\,N^2)+3\e d_c\,\frac{k}{\mu(B)}.
	$$
	Dividing by $k/\mu(B)$ and letting $k\to\infty$ yields $h_2-h_1\leq3\e d_c$.
	This completes the proof.
\end{proof}

%----------------------------------------------------------------------
\subsection{Proof of Theorem~\ref{Thm:Entropy-Capture}}\label{SEC:Proof-Capture}
%----------------------------------------------------------------------

\begin{proof}[Proof of Theorem~\ref{Thm:Entropy-Capture}]
	By Lemma~\ref{Coro:finite-entropy}, we have $h_\mu(f,\eta)\leq h_\mu(f)<\infty$.
	We now prove the reverse inequality.
	If $d_c=0$ (i.e., $\mu$ has no zero Lyapunov exponents), then the equality $h_\mu(f,\eta)=h_\mu(f)$ follows from the arguments in \cite[Section~7]{BY1} and \cite[Section~6.3]{LZ2024}, which apply directly to $C^{1+\alpha}$ maps using Theorem~\ref{Thm:Unstable} and Lemma~\ref{Lem:Unstable-Char}.
	We therefore assume that $d_c\geq1$.
	
	Fix any $\gamma>0$ and choose $\e_\gamma\in (0,\gamma)$ sufficiently small as in Section~\ref{SEC:Charts}.
	For this choice of $\e_\gamma$, we construct the corresponding Lyapunov charts, a compact unstable stack $S_\gamma$, and an $f$-decreasing measurable partition $\eta_\gamma$ subordinate to $W^u$ by Proposition~\ref{Prop:Subord-LZ}.
	By Proposition~\ref{Prop:Quotient-Coord}, there exist a compact set $B_{\gamma}\subset S_\gamma$ with $\mu(B_\gamma)>0$ and a number $\delta_\gamma>0$.	
	Since both $\eta$ and $\eta_\gamma$ are subordinate to $W^u$, Lemma~\ref{Lem:Subord-Entropy-Indep} gives $h_\mu(f,\eta)=h_\mu(f,\eta_\gamma)$.
	
	By Lemma~\ref{Lem:Return-Radius}, there exists a countable Borel partition $\cP_\gamma$ of $\cA$ with $H_\mu(\cP_\gamma)<\infty$ that is adapted to $(\{\Psi_x\},\delta_\gamma)$.
	Choose a finite Borel partition $\cP_0$ of $\cA$ such that $h_\mu(f,\cP_0)>h_\mu(f)-\gamma$.
	Define
	$$
	\cQ:=\cP_\gamma\vee\cP_0\vee\{S_\gamma\cap\cA,\cA\setminus S_\gamma\}\vee\{B_\gamma,\cA\setminus B_\gamma\},
	\quad
	\eta_2:=\cQ^+,
	\quad
	\eta_1:=\eta_\gamma\vee\eta_2.
	$$
	Then $H_\mu(\cQ)<\infty$, and $\cQ$ is adapted to $(\{\Psi_x\},\delta_\gamma)$ since it refines $\cP_\gamma$.
	By Lemma~\ref{Lem:Enlargement}, we have
	$$
	h_\mu(f,\eta_2)=h_\mu(f,\cQ)\geq h_\mu(f,\cP_0)>h_\mu(f)-\gamma
	\quad\text{and}\quad
	h_\mu(f,\eta_1)=h_\mu(f,\eta_{\gamma})=h_\mu(f,\eta).
	$$
	Applying Proposition~\ref{Prop:Transverse-Entropy} yields
	$$
	h_\mu(f)-h_\mu(f,\eta)
	< \gamma+h_\mu(f,\eta_2)-h_\mu(f,\eta_1)
	\leq \gamma+3\e_\gamma d_c\leq (3d_c+1)\gamma.
	$$
    Since $\gamma>0$ is arbitrary, we conclude that $h_\mu(f,\eta)=h_\mu(f)$.
\end{proof}

%======================================================================
\section{Proof of the main theorems}\label{SEC:Proof}
%======================================================================

\subsection{Proof of Theorem~\ref{thm:A}}\label{SEC:Proof-A}
We first give the proof in the ergodic case.
We will use the entropy criterion for the SRB property given in \cite[Lemma~6.2]{LZ2024}.
\begin{Lemma}\label{Lem:LZ-Density}
	Assume that \textup{(H1)--(H3)} hold and that $\mu$ is an ergodic $f$-invariant probability measure with $\lambda_1>0$.
	Let $\eta$ be the measurable partition subordinate to $W^u$ constructed in Proposition~\ref{Prop:Subord-LZ}.
	If
	$$
	h_\mu(f,\eta)=H_\mu(f^{-1}\eta\mid\eta)=\int\log\det(D_xf|_{E^u(x)})\,{\rm d}\mu(x),
	$$
	then $\mu$ is an SRB measure.
\end{Lemma}
	Although \cite[Section~6.3]{LZ2024} starts with the hypotheses of Theorem~B therein, which exclude zero Lyapunov exponents, the proof of Lemma~6.2 therein relies only on Lemma~3.1, Proposition~4.1, Lemma~5.3, and Proposition~5.1, none of which requires the absence of zero Lyapunov exponents or finite box dimension.
	The assumption of nonzero Lyapunov exponents is used only in the subsequent proof of $H_\mu(f^{-1}\eta\mid\eta)=h_\mu(f)$, which we have established without this assumption in Theorem~\ref{Thm:Entropy-Capture}.
	
	Moreover, although $C^2$ regularity is assumed in \cite{LZ2024}, the proofs of Theorem~A and Lemma~6.2 therein remain valid in the $C^{1+\alpha}$ setting, since the H\"older distortion estimates in Lemma~\ref{Lem:bounded-distortion} suffice to replace the Lipschitz distortion estimates in \cite[Proposition~4.1]{LZ2024} in the construction of conditional densities.
\begin{proof}[Proof of Theorem~\ref{thm:A}]
	If $\mu$ is an SRB measure, then by the same argument as in	the proof of \cite[Theorem~A]{LZ2024}, we have Pesin's entropy formula $h_\mu(f)=\sum_i m_i\lambda_i^+$.

	Conversely, assume that $h_\mu(f)=\sum_i m_i\lambda_i^+$.
	Let $\eta$ be the subordinate partition given by Proposition~\ref{Prop:Subord-LZ}.
	By Theorem~\ref{Thm:Entropy-Capture} and \cite[Proposition~4.7]{BY1} (see also \cite[Proposition~3.1]{LZ2024}), we have
	$$
	h_\mu(f,\eta)=h_\mu(f)=\sum_i m_i\lambda_i^+
	=\int\log\det(D_xf|_{E^u(x)})\,{\rm d}\mu(x).
	$$
	It then follows from Lemma~\ref{Lem:LZ-Density} that $\mu$ is an SRB measure.
\end{proof}

%----------------------------------------------------------------------
\subsection{SRB measures, ergodic decomposition, and proof of Theorem~\ref{thm:B}}\label{SEC:Proof-B}
%----------------------------------------------------------------------

Throughout this subsection, we assume that $(f,\mu)$ satisfies \textup{(H1)--(H3)} and that $\mu$ is an $f$-invariant Borel probability measure with $\lambda_1(x)>0$ for $\mu$-almost every $x$.
Since $f|_{\cA}:\cA\to\cA$ is a homeomorphism of the compact metric space $\cA$, Birkhoff's ergodic theorem yields an $f$-invariant Borel set $\cA_0\subset\Lambda\cap\cA$ with $\mu(\cA_0)=1$ such that, for every $x\in\cA_0$, the empirical measures converge in the weak-$*$ topology:
$$
\mu_x:=\lim_{n\to\infty}\frac{1}{n}\sum_{k=0}^{n-1}\delta_{f^{-k}(x)},
$$
where $\mu_x$ is an ergodic $f$-invariant probability measure and $\delta_x$ denotes the Dirac measure at $x$.
Moreover, by the ergodic decomposition theorem, we have
$$
\mu=\int_{\cA}\mu_x\,{\rm d}\mu(x).
$$
Let $\cE$ be the measurable partition of $\cA_0$ into the sets $\cE(x):=\{y\in\cA_0:\mu_y=\mu_x\}$.
By the uniqueness of conditional measures, we have $\mu_{\cE(x)}=\mu_x$ for $\mu$-almost every $x\in\cA_0$.
The following lemma establishes the equivalence of the SRB property under ergodic decomposition, without assuming \textup{(H4)}.
\begin{Lemma}\label{Lem:SRB-Erg-Decomp}
Assume that \textup{(H1)--(H3)} hold and that $\lambda_1(x)>0$ for $\mu$-almost every $x$.
Then $\mu$ is an SRB measure if and only if $\mu_x$ is an SRB measure for $\mu$-almost every $x\in\cA$.
\end{Lemma}
We first prove Theorem~\ref{thm:B} assuming this lemma.
\begin{proof}[Proof of Theorem~\ref{thm:B}]
	For any $f$-invariant Borel probability measure $\nu$ on $\cA$ satisfying \textup{(H1)--(H4)}, define
	$$
	\Delta(\nu):=\int_{\cA}\lambda_{\Sigma}^+(x)\,{\rm d}\nu(x)-h_\nu(f).
	$$
	By Lemma~\ref{Coro:finite-entropy} and Ruelle's inequality (Lemma~\ref{Lem:Ruelle}), we have $h_\nu(f)<\infty$ and $\Delta(\nu)\in[0,+\infty]$.
	Since $\mu=\int_{\cA}\mu_x\,{\rm d}\mu(x)$, for $\mu$-almost every $x\in\cA$, the pair $(f,\mu_x)$ satisfies \textup{(H1)--(H4)} and $\lambda_1(y)>0$ for $\mu_x$-almost every $y\in\cA$.
	Moreover, by the affinity of metric entropy under ergodic decomposition, we have
	$$
	\Delta(\mu)=\int_{\cA}\Delta(\mu_x)\,{\rm d}\mu(x).
	$$
	Since $\Delta(\mu_x)\geq0$ for $\mu$-almost every $x\in\cA$, combining Theorem~\ref{thm:A} with Lemma~\ref{Lem:SRB-Erg-Decomp} yields
	\begin{align*}
		\Delta(\mu)=0
		&\iff \Delta(\mu_x)=0\quad\text{for }\mu\text{-almost every }x\\
		&\iff \mu_x\text{ is an SRB measure for }\mu\text{-almost every }x\\
		&\iff \mu\text{ is an SRB measure},
	\end{align*}
	which completes the proof of Theorem~\ref{thm:B}.
\end{proof}

\begin{proof}[Proof of Lemma~\ref{Lem:SRB-Erg-Decomp}]
	We first construct a measurable partition $\eta$ of $(\cB,\mu)$ subordinate to $W^u$, without requiring $\eta$ to be $f$-decreasing.
	Recall from \eqref{eq:lambda0} that for each $z\in\Lambda$,
	$$
	\lambda_0(z):=\min\big\{|\lambda_\alpha(z)|,\,|\lambda_i(z)|:\lambda_i(z)\neq0\big\}>0.
	$$
	After discarding a $\mu$-null set if necessary, we decompose $\Lambda$ into countably many pairwise disjoint $f$-invariant Borel sets
	$$
	\Lambda_{m,n,k}:=\Bigl\{z\in\Lambda:\dim E^u(z)=m,\ \dim E^c(z)=n,\ \frac{1}{k}\leq\lambda_0(z)<\frac{1}{k-1}\Bigr\},
	$$
	where $m\geq1$, $n\geq0$, and $k\geq1$, with the convention $1/0:=+\infty$.
	
	On each $\Lambda_{m,n,k}$ with positive $\mu$-measure, we construct Lyapunov charts, Pesin sets, and local unstable manifolds $W_{\loc}^u$ as in Sections~\ref{SEC:Charts}--\ref{SEC:Unstable}.
	Covering these Pesin sets by countably many compact unstable stacks $S_i:=S(x_i,r_i,\kappa)$ ($\kappa\in(1,2)$), as in \eqref{eq:ustak}, with $\mu(\partial B(x_i,\kappa r_i))=0$, we obtain $\mu\bigl(\bigcup_{i\geq1}S_i\bigr)=1$.
	Let $\xi_i$ denote the partition of $S_i$ into unstable plaques, and set
	$$
	D_1:=S_1,\qquad D_i:=S_i\setminus\bigcup_{j<i}S_j\quad(i\geq2).
	$$
	We define a measurable partition $\eta$ of $(\cB,\mu)$ on $\bigcup_{i\geq1}D_i$ by setting $\eta|_{D_i}:=\xi_i|_{D_i}$ for every $i\geq1$.
	Each plaque of $S_i$ is obtained by intersecting the interior of a local unstable manifold with $B(x_i,\kappa r_i)$.
	Since $\mu(\partial B(x_i,\kappa r_i))=0$ and the finite union $\bigcup_{j<i}S_j$ is closed in $\cB$, for $\mu$-almost every $y\in D_i$, the set $\operatorname{int}B(x_i,\kappa r_i)\setminus\bigcup_{j<i}S_j$ is an open neighborhood of $y$ in $\cB$.
	Consequently, $\eta(y)=\xi_i(y)\setminus\bigcup_{j<i}S_j$ contains an open neighborhood of $y$ in the intrinsic topology of $W^u(y)$.
	Moreover, backward contraction along local unstable manifolds ensures that Definition~\ref{Def:Subordinate}{\rm (3)} holds.
	Thus $\eta$ is subordinate to $W^u$ with respect to $\mu$.
	
	Since $\mu=\int_{\cA}\mu_x\,{\rm d}\mu(x)$ and the conditions of Definition~\ref{Def:Subordinate} hold $\mu$-almost everywhere, $\eta$ is also subordinate to $W^u$ with respect to $\mu_x$ for $\mu$-almost every $x\in\cA$.
	Recall the choice of $\cA_0$.
	Restricting $\eta$ to $\cA_0$ (which does not change its conditional measures modulo $\mu$), we claim that $\cE\leq\eta|_{\cA_0}$ modulo $\mu$.
	
	Indeed, for any $x,y\in\cA_0$ with $y\in\eta(x)\subset W^u(x)$, Remark~\ref{Rem:Unstable-Intrinsic} gives $|f^{-k}(x)-f^{-k}(y)|\to0$ as $k\to\infty$.
	Then for every continuous function $\varphi:\cA\to \RR $, we have $\int_{\cA}\varphi\,{\rm d}\mu_x=\int_{\cA}\varphi\,{\rm d}\mu_y$.
	Hence $\mu_x=\mu_y$, and so, $y\in\cE(x)$.
	
	Since $\mu_{\cE(x)}=\mu_x$ for $\mu$-almost every $x\in\cA$ and $\cE\leq\eta$ modulo $\mu$, the uniqueness of conditional measures gives
	$$
	(\mu_x)_{\eta(y)}=\mu_{\eta(y)}\quad\text{for }\mu\text{-almost every }x\in\cA\text{ and }\mu_x\text{-almost every }y.
	$$
	By Remark~\ref{Rem:SRB-equiv} and the ergodic decomposition $\mu=\int_{\cA}\mu_x\,{\rm d}\mu(x)$, $\mu$ is an SRB measure if and only if $\mu_{\eta(y)}\ll\nu_y$ for $\mu$-almost every $y$, which is equivalent to $(\mu_x)_{\eta(y)}\ll\nu_y$ for $\mu$-almost every $x$ and $\mu_x$-almost every $y$.
	In other words, $\mu$ is an SRB measure if and only if $\mu_x$ is an SRB measure for $\mu$-almost every $x\in\cA$.
\end{proof}

\phantomsection

\bigskip
\begingroup
\footnotesize
\setlength{\parindent}{0pt}

\textbf{Wenhui Ma}\\
Center for Dynamical Systems and Differential Equations,\\
School of Mathematical Sciences, Soochow University, Suzhou 215006, P.R. China\\
\textit{E-mail:} \texttt{mwh\_suda@163.com}

\bigskip
\textbf{Chiyi Luo}\\
School of Mathematics and Statistics, Jiangxi Normal University, Nanchang 330022, P.R. China\\
\textit{E-mail:} \texttt{luochiyi98@gmail.com}

\bigskip
\textbf{Yun Zhao}\\
Center for Dynamical Systems and Differential Equations,\\
School of Mathematical Sciences, Soochow University, Suzhou 215006, P.R. China\\
\textit{E-mail:} \texttt{zhaoyun@suda.edu.cn}\par
\endgroup

\addcontentsline{toc}{section}{\refname}
\begin{thebibliography}{99}

\bibitem{Blumenthal16}
A.~Blumenthal,
\emph{A volume-based approach to the multiplicative ergodic theorem on Banach spaces},
Discrete Contin. Dyn. Syst. \textbf{36} (2016), 2377--2403.

\bibitem{BY1}
A.~Blumenthal and L.-S.~Young,
\emph{Entropy, volume growth and SRB measures for Banach space mappings},
Invent. Math. \textbf{207} (2017), 833--893.

\bibitem{BY2}
A.~Blumenthal and L.-S.~Young,
\emph{Absolute continuity of stable foliations for mappings of Banach spaces},
Comm. Math. Phys. \textbf{354} (2017), 591--619.

\bibitem{Bowen08}
R.~Bowen,
\emph{Equilibrium States and the Ergodic Theory of Anosov Diffeomorphisms},
2nd rev. ed., Lecture Notes in Math., vol.~470, Springer-Verlag, Berlin, 2008.

\bibitem{Brown}
A.~Brown,
\emph{Smoothness of stable holonomies inside center-stable manifolds},
Ergodic Theory Dynam. Systems \textbf{42} (2022), 3593--3618.

\bibitem{CV77}
C.~Castaing and M.~Valadier,
\emph{Convex Analysis and Measurable Multifunctions},
Lecture Notes in Math., vol.~580, Springer-Verlag, Berlin, 1977.

\bibitem{GTQ14}
C.~Gonz\'alez-Tokman and A.~Quas,
\emph{A semi-invertible operator Oseledets theorem},
Ergodic Theory Dynam. Systems \textbf{34} (2014), 1230--1272.

\bibitem{HPS77}
M.~W.~Hirsch, C.~C.~Pugh, and M.~Shub,
\emph{Invariant Manifolds},
Lecture Notes in Math., vol.~583, Springer-Verlag, Berlin--New York, 1977.

\bibitem{Led84}
F.~Ledrappier,
\emph{Propri\'et\'es ergodiques des mesures de Sina\"{\i}},
Publ. Math. Inst. Hautes \'Etudes Sci. \textbf{59} (1984), 163--188.

\bibitem{LS1983}
F.~Ledrappier and J.-M.~Strelcyn,
\emph{A proof of the estimation from below in Pesin's entropy formula},
Ergodic Theory Dynam. Systems \textbf{2} (1982), 203--219.

\bibitem{LY85}
F.~Ledrappier and L.-S.~Young,
\emph{The metric entropy of diffeomorphisms. Part I: Characterization of measures satisfying Pesin's entropy formula},
Ann. of Math. (2) \textbf{122} (1985), 509--539.

\bibitem{LS13}
Z.~Li and L.~Shu,
\emph{The metric entropy of random dynamical systems in a Hilbert space: characterization of invariant measures satisfying Pesin's entropy formula},
Discrete Contin. Dyn. Syst. \textbf{33} (2013), 4123--4155.

\bibitem{LS14}
Z.~Li and L.~Shu,
\emph{The metric entropy of random dynamical systems in a Banach space: Ruelle inequality},
Ergodic Theory Dynam. Systems \textbf{34} (2014), 594--615.

\bibitem{LLL16}
Z.~Lian, P.~Liu, and K.~Lu,
\emph{SRB measures for a class of partially hyperbolic attractors in Hilbert spaces},
J. Differential Equations \textbf{261} (2016), 1532--1603.

\bibitem{LLL17}
Z.~Lian, P.~Liu, and K.~Lu,
\emph{Existence of SRB measures for a class of partially hyperbolic attractors in Banach spaces},
Discrete Contin. Dyn. Syst. \textbf{37} (2017), 3905--3920.

\bibitem{LL2010}
Z.~Lian and K.~Lu,
\emph{Lyapunov exponents and invariant manifolds for random dynamical systems in a Banach space},
Mem. Amer. Math. Soc. \textbf{206} (2010), no.~967, vi+106~pp.

\bibitem{LM2020}
Z.~Lian and X.~Ma,
\emph{Existence of periodic orbits and horseshoes for mappings in a separable Banach space},
J. Differential Equations \textbf{269} (2020), 11694--11738.

\bibitem{LY2011}
Z.~Lian and L.-S.~Young,
\emph{Lyapunov exponents, periodic orbits and horseshoes for mappings of Hilbert spaces},
Ann. Henri Poincar\'e \textbf{12} (2011), 1081--1108.

\bibitem{LWY13}
K.~Lu, Q.~Wang, and L.-S.~Young,
\emph{Strange attractors for periodically forced parabolic equations},
Mem. Amer. Math. Soc. \textbf{224} (2013), no.~1054, v+85~pp.

\bibitem{LZ2024}
C.~Luo and Y.~Zhao,
\emph{Characterization of SRB measures for random dynamical systems in a Banach space},
J. Differential Equations \textbf{413} (2024), 411--461.

\bibitem{MLZ2026}
W.~Ma, C.~Luo, and Y.~Zhao,
\emph{The Bernoulli property of Sinai--Ruelle--Bowen measures in Banach spaces},
arXiv:2612.42153 (2026).

\bibitem{Mane83}
R.~Ma\~n\'e,
\emph{Lyapounov exponents and stable manifolds for compact transformations},
in \emph{Geometric Dynamics} (Rio de Janeiro, 1981),
Lecture Notes in Math., vol.~1007, Springer, Berlin, 1983, pp.~522--577.

\bibitem{Pes77}
Ya.~B.~Pesin,
\emph{Characteristic Lyapunov exponents and smooth ergodic theory},
Russian Math. Surveys \textbf{32} (1977), 55--114.

\bibitem{Rokhlin67}
V.~A.~Rokhlin,
\emph{Lectures on the entropy theory of measure-preserving transformations},
Russian Math. Surveys \textbf{22} (1967), no.~5, 1--52.

\bibitem{Ruelle76}
D.~Ruelle,
\emph{A measure associated with Axiom-A attractors},
Amer. J. Math. \textbf{98} (1976), 619--654.

\bibitem{Ruelle}
D.~Ruelle,
\emph{An inequality for the entropy of differentiable maps},
Bol. Soc. Brasil. Mat. \textbf{9} (1978), no.~1, 83--87.

\bibitem{Ruelle1982}
D.~Ruelle,
\emph{Characteristic exponents and invariant manifolds in Hilbert space},
Ann. of Math. (2) \textbf{115} (1982), 243--290.

\bibitem{Sinai72}
Ya.~G.~Sina\u{\i},
\emph{Gibbs measures in ergodic theory},
Russian Math. Surveys \textbf{27} (1972), no.~4, 21--64.

\bibitem{Thie87}
P.~Thieullen,
\emph{Fibr\'es dynamiques asymptotiquement compacts. Exposants de Lyapounov. Entropie. Dimension},
Ann. Inst. H. Poincar\'e Anal. Non Lin\'eaire \textbf{4} (1987), 49--97.

\end{thebibliography}
\end{document}